\documentclass{amsart}
\usepackage[utf8]{inputenc}
\usepackage[T1]{fontenc}
\usepackage{amsmath,amsthm,amssymb, mathrsfs, fancyhdr, color, graphicx, url,caption, float, scrextend, array, pifont, soul,textcomp, xcolor, wrapfig, enumitem, stackengine, mathtools} %, hyperref}
\usepackage{csquotes} 
\usepackage{soul}
\usepackage{listings}
\usepackage[
left=3cm,
right=3cm,
top=2cm,
bottom=2cm
]{geometry}
\usepackage{tikz,xcolor,tikz-cd}
\usepackage{todonotes}
\usepackage{nth}
\usepackage[colorlinks=true, urlcolor=black, citecolor=black,
linkcolor=black, hyperfootnotes=true]{hyperref}

\stackMath
\newcommand\tsup[2][2]{%
 \def\useanchorwidth{T}%
  \ifnum#1>1%
    \stackon[-1pt]{\tsup[\numexpr#1-1\relax]{#2}}{\hspace{1pt}\scriptstyle\sim}%
  \else%
    \stackon[.5pt]{#2}{\hspace{1pt}\scriptstyle\sim}%
  \fi%
}

\newcommand{\nc}{\newcommand}
\nc{\Opn}{\mathrm{O}}

\nc{\cO}{\mathcal{O}}

\nc{\ram}{\mathsf{Ramsey}}
\nc{\soo}[1]{\mathsf{S}_1(\Op,\Op)}
\nc{\swl}[1]{\mathsf{S}_1(\Om,\Lambda)}
\nc{\swg}[1]{\mathsf{S}_1(\Om,\Ga)}
\nc{\goo}[1]{\gone(\Op,\Op)}
\nc{\gwo}{\gone(\Om,\cO)}
\nc{\gwl}[1]{\gone(\Om(#1),\Lambda(#1))}
\nc{\soox}[1]{\mathsf{S}_1(\cO(#1),\cO(#1))}
\nc{\swlx}[1]{\mathsf{S}_1(\Om(#1),\Lambda(#1))}
\nc{\goox}[1]{\gone(\cO(#1),\cO(#1))}
\nc{\gwox}[1]{\gone(\Om(#1),\cO(#1))}
\nc{\gwlx}[1]{\gone(\Om(#1),\Lambda(#1))}
\nc{\mich}[1]{{(#1)_\mathrm{M}}}
\nc{\michk}[2]{{(#1)^{#2}_\mathrm{M}}}
\nc{\PNM}{{\PN_\mathrm{M}}}
\nc{\sfinwl}{\mathsf{S}_{\mathrm{fin}}(\Om,\Lambda)}
\nc{\gfinoo}{\gfin(\cO,\cO)}
\nc{\gfinwo}{\gfin(\Om,\cO)}
\nc{\gfinwl}{\gfin(\Om,\Lambda)}
\nc{\sfinoox}[1]{\mathsf{S}_{\mathrm{fin}}(\cO(#1),\cO(#1))}
\nc{\sfinwlx}[1]{\mathsf{S}_{\mathrm{fin}}(\Om,\Lambda)}
\nc{\sfinwwx}[1]{\mathsf{S}_{\mathrm{fin}}(\Om(#1),\Om(#1))}
\nc{\gfinoox}[1]{\gfin(\cO(#1),\cO(#1))}
\nc{\gfinwox}[1]{\gfin(\Om(#1),\cO(#1))}
\nc{\gfinwlx}[1]{\gfin(\Om(#1),\Lambda(#1))}

\nc{\mc}{\mathcal}
\nc{\thusfar}{\my{--- Edited thus far ---}}
\nc{\lei}{\le^\oo}
\nc{\sqsubs}{\sqsubseteq^*}
\nc{\card}[1]{\left|#1\right|}
\nc{\medcard}[1]{\biggl|\,#1\,\biggr|}
\nc{\smallmedcard}[1]{\bigl|\,#1\,\bigr|}
\nc{\smallcard}[1]{|\,#1\,|}
\nc{\bds}{bidirectional $\roth$-scale}
\nc{\bfP}{\mathbf{P}}
\nc{\bfQ}{\mathbf{Q}}
\nc{\bbT}{\mathbb{T}}
\nc{\bbZ}{\mathbb{Z}}
\nc{\bbN}{\mathbb{N}}%{\w}
\nc{\bbC}{\mathbb{C}}%{\w}
\nc{\beq}{\begin{equation}}
\nc{\eeq}{\end{equation}}
\nc{\beqs}{\begin{equation*}}
\nc{\eeqs}{\end{equation*}}
\nc{\mbq}{\mb{?}}
\nc{\mb}[1]{{\mbox{\textbf{#1}}}}
\nc{\nop}{$\times$}
\nc{\fbn}{\!\!\fbox{\!\nop\!}\!\!}
\nc{\yup}{\checkmark}
\nc{\forces}{\Vdash}
\nc{\name}[1]{\dot{#1}}
\nc{\tf}{\my{FINISHED THUS FAR}}
\nc{\FU}{Fr\'echet--Urysohn}
\nc{\gs}{$\gamma$~space}
\nc{\Gab}{\Gamma_{\mathrm{B}}}
\nc{\Omb}{\Omega_{\mathrm{B}}}
\nc{\Ga}{\Gamma}
\nc{\Om}{\Omega}
\nc{\smallbinom}[2]{\begin{psmallmatrix} #1\\ #2 \end{psmallmatrix}}
\nc{\bgamma}{\smallbinom{\Om}{\Ga}}

\nc{\productive}[2]{(#1,\allowbreak #2)^\x}
\nc{\prdct}[1]{#1^\x}
\nc{\Sel}{\mathsf{S}}
\nc{\sset}[2]{\{\,#1 : #2\,\}}
\nc{\smb}[1]{{\!\!\mb{#1}\!\!}}
\nc{\medset}[2]{{\biggl\{\,#1 : #2\,\biggr\}}}
\nc{\smallmedset}[2]{{\bigl\{\,#1 : #2\,\bigr\}}}
\nc{\set}[2]{{\left\{\,#1 : #2\,\right\}}}
\nc{\seq}[2]{{\la\, #1 : #2\,\ra}}
\nc{\eseq}[1]{#1_0, \allowbreak #1_1, \allowbreak\dotsc} %explicit sequence

\nc{\eseqint}[3]{#1_{#2}, \allowbreak\dotsc,\allowbreak #1_{#3}} %explicit sequence
\nc{\eseqstart}[2]{#1_{#2},\allowbreak #1_{#2+1},\dotsc } %explicit sequence
\nc{\eprod}[1]{#1_{1}\times \allowbreak#1_{2}\times\dotsb}

\nc{\shortprod}[1]{\prod_{n=1}^\infty{#1}_n}

\nc{\eprodint}[3]{#1_{#2}\times \allowbreak\dotsb\times\allowbreak #1_{#3}}

\nc{\seleseq}[1]{#1_1\in \mathcal{#1}_1, \allowbreak #1_2\in \mathcal{#1}_2, \allowbreak\dotsc}
\nc{\cube}{(\Cantor)^\bbN}
\nc{\Match}{\op{Match}}
\nc{\concat}[1]{\hat{\phantom{a}}\langle #1\rangle}
\nc{\poset}{\mathbb{P}}
\nc{\fn}[1]{{\op{Fn}(#1\times\w,2)}}
\nc{\linadd}{\op{linadd}}
\nc{\nonprod}{\non^\x}
\nc{\alephes}{{\aleph_0}}
\nc{\my}[1]{{\color{red}{#1}}}
\nc{\later}[1]{{\color{green} #1}}
\nc{\BTs}[1]{{\color{green} #1 (BT)}}
\nc{\Cp}{\op{C}_\mathrm{p}}
\nc{\Bp}{\op{B}_p}
\nc{\Pa}[8]{\bibitem{#1} {#2}, \emph{#3}, {#4} \textbf{#5} ({#6}), {#7}--{#8}.}
\nc{\tPa}[5]{\bibitem{#1} {#2}, \emph{#3}, {#4}, to appear.}
\nc{\sPa}[4]{\bibitem{#1} {#2}, \emph{#3}, {#4}, submitted.}
\nc{\Bc}[9]{\bibitem{#1} {#2}, \emph{#3}, in: \textbf{#4} (#5), #6 #7, #8--#9.}
\nc{\fD}{\mathfrak{D}}
\nc{\fX}{\mathfrak{X}}
\nc{\Onbd}{\Op_{\mathrm{nbd}}} %{\Op_{\mathsf{nbd}}}
\nc{\Omnb}{\Om_{\mathrm{nbd}}} %{\Om_{\mathsf{nbd}}}
\nc{\od}{\mathfrak{od}}
\nc{\Setting}[7]{\xymatrix@R=4pt@C=7pt{#1\ar@{-}[r]&#2\ar@{-}[r]&#3\\&#4\ar@{-}[u]\\
#5\ar@{-}[uu]\ar@{-}[r] & #6\ar@{-}[u]\ar@{-}[r] & #7\ar@{-}[uu]}}
\nc{\mx}[1]{\begin{matrix}#1\end{matrix}}
\nc{\plim}{p\txt{-}\lim}
\nc{\Bgp}{{\Z^\bbN}}
\nc{\Cgp}{{{\Z_2}^\bbN}}
\nc{\Cite}[1]{\textbf{[#1]}}
\nc{\Next}[1]{{#1^+}}
\nc{\cFin}{\mathrm{cF}}
\nc{\scsp}{\text{-scale space}}
\nc{\cfn}{\text{cofinal}\ }
\nc{\Con}{\text{Concentrated}}
\nc{\Lind}{\text{Lindel\"of}\,}
\nc{\con}{\text{-Concentrated}}
\nc{\lind}{\text{-Lindel\"of}\,}
\nc{\ctbl}{\text{countably }\allowbreak}
\nc{\Hur}{\text{Hurewicz}}
\nc{\intvl}[2]{{[#1(#2),\allowbreak #1(#2\!+\!1))}}
\nc{\Bdd}{\mathbf{B}}
\nc{\Dfin}{\mathfrak{D}_\mathrm{fin}}
\nc{\grbl}{{\mbox{\textit{\tiny gp}}}}
\nc{\bbP}{\mathbb{P}}
\nc{\BOfat}{\B_{\Om_{\mathrm{fat}}}}%\B_{\mathrm{fat}}}
\nc{\Bgood}{\B_{\mathrm{good}}}
\nc{\compactN}{\cl{\mathbb{N}}}
\nc{\blocks}[2]{\op{cl}_{#2}(#1)}
\nc{\blocksplus}[2]{\op{cl}^+_{#2}(#1)}
\nc{\arx}[1]{\texttt{http://arxiv.org/math/#1}}
\nc{\bq}{\begin{quote}}
\nc{\eq}{\end{quote}}
\nc{\cl}[1]{\overline{#1}}
\nc{\Cl}[2]{\mathrm{cl}_{#1}(#2)}
\nc{\CH}{the Continuum Hypothesis}
\nc{\MA}{Martin's Axiom}
\nc{\Bfat}{\B_\mathrm{fat}}
\nc{\inv}{^{-1}}
\nc{\Cantor}{{2^\w}}
\nc{\bP}{\mathbf{P}}
\nc{\bof}{\op{\fb}}
\nc{\dof}{\op{\fd}}
\nc{\bofF}{\bof(\cF)}
\nc{\sr}[3]{\underset{\mbox{#3}}{\mbox{#1}}}
\nc{\gp}{\binom{\Om}{\Ga}}
\nc{\gpsmall}{\mbox{$\gp$}}
\nc{\gig}{\gimel}%{\gimel\Ga}
\nc{\gns}{\sone(\Om,\gig)}
\nc{\nsr}[2]{#1}
\nc{\Srg}{{\mathbb{S}}}
\nc{\Srgs}{{\mathbb{S}^*}}
\nc{\NN}{{\w^{\w}}}
\nc{\ZN}{{\Z^{\bbN}}}
\nc{\NNup}{{\bbN^{\uparrow\bbN}}}
\nc{\NNupb}{{b^{\uparrow\bbN}}}
\nc{\Pof}{\op{P}}
\nc{\PN}{{\Pof(\w)}}
\nc{\rothx}[1]{{[#1]^{\mbox{\tiny $\infty$}}}}
\nc{\tx}{{\tilde{x}}}
\nc{\roth}{{[\w]^{\w}}}
\nc{\roths}{{[b]^{\mbox{\tiny $\infty$}}}} 
\nc{\Fin}{\mathrm{Fin}}
\nc{\ici}{[\w]^{ \w, \w}}%{{[\bbN]^{(\aleph_0,\aleph_0)}}}
\nc{\icikap}{[\kappa]^{ \kappa, \kappa}}
\nc{\Inc}{{\compactN^{\uparrow\bbN}}}
\nc{\powInc}[1]{{\big(\Inc\big)^{#1}}}
\nc{\powFin}[1]{{\big(\Fin\big)^{#1}}}
\nc{\powPN}[1]{{\big(\PN\big)^{#1}}}
\nc{\NcompactN}{{\compactN^\bbN}}
\nc{\Uarrow}{\smash{\big\uparrow}}
\nc{\LE}{\preccurlyeq}
\nc{\GE}{\succcurlyeq}
\nc{\op}{\operatorname}
\nc{\im}{\op{Im}}
\nc{\Span}{\op{span}}
\nc{\maxfin}{\op{maxfin}}
\nc{\ran}{\op{range}}
\nc{\iso}{\cong}
\nc{\Madd}{{\M}^\star}
\nc{\cI}{\mathcal{I}}
\nc{\cJ}{\mathcal{J}}
\nc{\scrA}{\mathscr{A}}
\nc{\scrB}{\mathscr{B}}
\nc{\scrC}{\mathscr{C}}
\nc{\scrD}{\mathscr{D}}
\nc{\scrF}{\mathscr{F}}
\nc{\scrK}{\mathscr{K}}
\nc{\A}{\D\forall}
\nc{\B}{\mathrm{B}}
\nc{\cB}{\mathcal{B}}
\nc{\cZ}{\mathcal{Z}}
\nc{\bB}{\mathbf{B}}
\nc{\BS}{\mathbf{B}(\mathcal{S})}
\nc{\BF}{\mathbf{B}(\mathcal{F})}
\nc{\BU}{\mathbf{B}(\mathcal{U})}
\nc{\cSp}{\mathcal{S}^+}
\nc{\cFp}{\mathcal{F}^+}
\nc{\cUp}{\mathcal{U}^+}

\nc{\BG}{\B_\Ga}
\nc{\BL}{\B_\Lambda}
\nc{\BT}{\B_\Tau}
\nc{\BTstar}{\B_{\Tau^*}}
\nc{\BO}{\B_\Om}
\nc{\DO}{\cD_\Om}
\nc{\KO}{\cK_\Om}
\nc{\CG}{C_\Ga}
\nc{\CL}{C_\Lambda}
\nc{\CT}{C_\Tau}
\nc{\CTstar}{C_{\Tau^*}}
\nc{\CO}{C_\Om}
\nc{\COgp}{C_{\Om^{\grbl}}}
\nc{\CLgp}{C_{\Lambda^{\grbl}}}
\nc{\BOgp}{\B_{\Om}^{\grbl}}
\nc{\BLgp}{\B_{\Lambda^{\grbl}}}
\nc{\sfC}{\mathsf{C}}
\nc{\sfD}{\mathsf{D}}
\nc{\bD}{\mathbf{D}}
\nc{\Tau}{\mathrm{T}}
\nc{\cA}{\mathcal{A}}
\nc{\cK}{\mathcal{K}}
\nc{\cD}{\mathcal{D}}
\nc{\cE}{\mathcal{E}}
\nc{\cF}{\mathcal{F}}
\nc{\cS}{\mathcal{S}}
\nc{\cT}{\mathcal{T}}
\nc{\cG}{\mathcal{G}}
\nc{\cY}{\mathcal{Y}}
\nc{\J}{\mathcal{J}}
\nc{\cL}{\mathcal{L}}
\nc{\cM}{\mathcal{M}}
\nc{\cN}{\mathcal{N}}
\nc{\cH}{\mathcal{H}}

\nc{\scF}{\mathscr{F}}
\nc{\scH}{\mathscr{H}}

\nc{\Op}{\mathrm{O}}
\nc{\rmA}{\mathrm{A}}
\nc{\rmF}{\mathrm{F}}
\nc{\rmB}{\mathrm{B}}
\nc{\rmD}{\mathrm{D}}
\nc{\rmP}{\mathrm{P}}
\nc{\cC}{\mathcal{C}}
\nc{\cP}{\mathcal{P}}
\nc{\bbQ}{\mathbb{Q}}
\nc{\bbR}{\mathbb{R}}
\nc{\cU}{\mathcal{U}}
\nc{\cX}{\mathcal{X}}
\nc{\cQ}{\mathcal{Q}}
\nc{\Un}{\bigcup}
\nc{\cV}{\mathcal{V}}
\nc{\cR}{\mathcal{R}}
\nc{\tcR}{\tilde{\mathcal{R}}}
\nc{\cW}{\mathcal{W}}
\nc{\Z}{{\mathbb Z}}
\nc{\Impl}{\Rightarrow}
\long\def\forget#1\forgotten{\marginpar{\textcolor{green}{Forgetting...}}}
\nc{\ft}{\mathfrak{t}}
\nc{\fb}{\mathfrak{b}}
\nc{\fc}{\mathfrak{c}}
\nc{\fd}{\mathfrak{d}}
\nc{\fg}{\mathfrak{g}}
\nc{\oo}{\infty}
\nc{\fr}{\mathfrak{r}}
\nc{\fk}{\mathfrak{k}}
\nc{\bidi}{\mathfrak{bidi}}
\nc{\fu}{\mathfrak{u}}
\nc{\fh}{\mathfrak{h}}
\nc{\fp}{\mathfrak{p}}
\nc{\fj}{\mathfrak{j}}
\nc{\fs}{\mathfrak{s}}
\nc{\w}{\omega}
\nc{\x}{\times}
\nc{\Iff}{\Leftrightarrow}

\nc{\nin}{\notin}
\nc{\cat}{\hat{\ }}
\nc{\sub}{\subseteq}
\nc{\spst}{\supseteq}
\nc{\sm}{\setminus}
\nc{\as}{\subseteq^*}%{\let\proclaim\relax}
\nc{\les}{\le^*}
\nc{\leinf}{\le^{\infty}}
\nc{\leS}{\le_S}
\nc{\leF}{\le_F}
\nc{\leU}{\le_U}
\nc{\rest}{\restriction}

\nc{\la}{\langle}
\nc{\ra}{\rangle}
\nc{\E}{\exists}
\nc{\dom}{\op{dom}}
\nc{\cov}{\op{cov}}
\nc{\add}{\op{add}}
\nc{\addmen}{\add(\Men{})}
\nc{\cof}{\op{cof}}
\nc{\cf}{\op{cf}}
\nc{\non}{\op{non}}
\nc{\unif}{\op{non}}
\nc{\COV}{\op{COV}}
\nc{\ADD}{\op{ADD}}
\nc{\COF}{\op{COF}}
\nc{\NON}{\op{NON}}
\nc{\impl}{\to}
\nc{\Lp}{\mathcal{L_\p}}
\nc{\Wlog}{without loss of generality}
\newtheorem{thm}{Theorem}[section]
\nc{\bthm}{\begin{thm}} \nc{\ethm}{\end{thm}}
\newtheorem{need}[thm]{Need}
\nc{\bneed}{\begin{need}\color{dg}} \nc{\eneed}{\end{need}}
\newtheorem{prop}[thm]{Proposition}
\nc{\bprp}{\begin{prop}} \nc{\eprp}{\end{prop}}
\newtheorem{fact}[thm]{Fact}
\nc{\bfct}{\begin{fact}} \nc{\efct}{\end{fact}}
\newtheorem{prob}[thm]{Problem}
\nc{\bprb}{\begin{prob}} \nc{\eprb}{\end{prob}}
\newtheorem{lem}[thm]{Lemma}
\nc{\blem}{\begin{lem}} \nc{\elem}{\end{lem}}
\newtheorem{app}[thm]{Application}
\nc{\bapp}{\begin{app}} \nc{\eapp}{\end{app}}
\newtheorem{claim}[thm]{Claim}
\nc{\bclm}{\begin{claim}} \nc{\eclm}{\end{claim}}
\newtheorem{cor}[thm]{Corollary}
\nc{\bcor}{\begin{cor}} \nc{\ecor}{\end{cor}}
\newtheorem{conj}[thm]{Conjecture}
\nc{\bcnj}{\begin{conj}} \nc{\ecnj}{\end{conj}}
\theoremstyle{definition}
\newtheorem{defn}[thm]{Definition}
\nc{\bdfn}{\begin{defn}} \nc{\edfn}{\end{defn}}
\newtheorem{obs}[thm]{Observation}
\nc{\bobs}{\begin{obs}} \nc{\eobs}{\end{obs}}
\theoremstyle{remark}
\newtheorem{rem}[thm]{Remark}
\nc{\brem}{\begin{rem}} \nc{\erem}{\end{rem}}
\newtheorem{cnv}[thm]{Convention}
\nc{\bcnv}{\begin{cnv}} \nc{\ecnv}{\end{cnv}}
\newtheorem{exam}[thm]{Example}
\nc{\bexm}{\begin{exam}} \nc{\eexm}{\end{exam}}
\nc{\bpf}{\begin{proof}} \nc{\epf}{\end{proof}
}
\nc{\be}{\begin{enumerate}}
\nc{\ee}{\end{enumerate}}
\nc{\bi}{\begin{itemize}}
\nc{\bimy}{\my{\begin{itemize}}
\nc{\eimy}{\end{itemize}}}
\nc{\itm}{\item}
\nc{\ei}{\end{itemize}}
\nc{\Subsection}[1]{\goodbreak\subsection*{#1}}%\ \par}

\nc{\sone}{\mathsf{S}_1}
\nc{\sfin}{\mathsf{S}_\mathrm{fin}}
\nc{\ufin}{\mathsf{U}_\mathrm{fin}}
\nc{\Split}{\mathsf{Split}}

\nc{\gone}{\mathsf{G}_1}    
\nc{\tgfin}{{\mathsf{G}}^*_\mathrm{fin}}
\nc{\gfin}{\mathsf{G}_\mathrm{fin}}

\nc{\men}[1]{\sfin(\Op(#1),\Op(#1))}
\nc{\sch}{\ufin(\cO,\Omega)}
\nc{\rothb}{\text{Rothberger}}%\sone(\cO,\cO)}
\nc{\pmen}{\sfin(\Omega,\Omega)}
\nc{\Rothb}{\sone(\Op,\Op)}

\nc{\prothb}{\sone(\Omega,\Omega)}
\nc{\tU}{{\tilde{U}}}
\nc{\tF}{{\tilde{F}}}
\nc{\tY}{{\tilde{Y}}}
\nc{\tX}{{\tsup[1]{X}}}
\nc{\dtX}{{\tsup[2]{X}}}
\nc{\dt}[1]{{\tsup[2]{#1}}}
\nc{\td}{{\tilde{d}}}
\nc{\tz}{{\tilde{z}}}
\nc{\cfd}{\cf(\fd)}

\nc{\msep}{\sfin(\cD,\cD)}
\nc{\rsep}{\sone(\cD,\cD)}
\nc{\cft}{\sfin(\Omega_{\mathbf{0}},\Omega_{\mathbf{0}})}
\nc{\scft}{\sone(\Omega_{\mathbf{0}},\Omega_{\mathbf{0}})}

\nc{\Umen}{U\text{-Menger}}%\ufin(\cO,\Gamma_U)}
\nc{\hur}{\ufin(\cO,\Gamma)}
\nc{\tUmen}{\tU\text{-Menger}}%{\ufin(\cO,\Gamma_{\tU})}

\nc{\Men}{\text{Menger}}
\nc{\Sch}{\text{Scheepers}}

\nc{\aspst}{\prescript{*}{}{\spst}\ }
\nc{\eqs}{=^*}
\nc{\ctblOm}{\Omega_{\mathrm{ctbl}}}
\nc{\GNga}{{\smallbinom{\Om}{\Ga}}}
\nc{\ctblga}{\smallbinom{\ctblOm}{\Ga}}

\nc{\nadd}{\cN_{\mathrm{add}}}
\nc{\ball}{\mathrm{B}}
\nc{\cOunif}{\cO^{\textrm{unif}}}

\nc{\sep}{
\vspace{2cm}
\noindent
\begin{minipage}{\textwidth}
	\textcolor{red}{\rule{\textwidth}{1pt}}
\end{minipage}
}
\nc{\FS}{\op{FS}}
\nc{\sums}{\op{SS}}
\nc{\SG}{\op{SG}}
\nc{\tSG}{\SG_\odot}
\nc{\G}{\op{G}}
\nc{\FSG}{\op{FSG}}
\nc{\FP}{\op{FP}}
\nc{\nonNadd}{\non(\nadd)}
\nc{\borga}{\Ga_\mathrm{Bor}}
\nc{\borw}{\Omega_\mathrm{Bor}}
\nc{\pick}{x}
\nc{\gen}{y}
\nc{\nullzind}{\sone(\{\Op_n^{\mathsf{unif}}\}_{n\in\bbN},\Ga)}
\nc{\nullzindf}[1]{\sone(\{\Op_{#1}^{\mathsf{unif}}\}_{n\in\bbN},\Ga)}

\definecolor{dg}{RGB}{42,101,24}

\nc{\myb}[1]{{\color{blue}{#1}}}
\nc{\mydg}[1]{{\color{dg}{#1}}}
\DeclareMathOperator{\eexists}{\exists}
\DeclareMathOperator{\fforall}{\forall}
\nc{\Exists}[1]{\bigl(\eexists #1\bigr)}
\nc{\Forall}[1]{\bigl(\fforall #1\bigr)}
\nc{\End}[1]{\bigl(#1\bigr)}
\nc{\dmo}[2]{\DeclareMathOperator{#1}{#2}}
\dmo{\Asc}{Asc}
\nc{\plusmin}{\wedge}

\nc{\cBsub}{{\cB^{\mbox{\tiny $\sub$}}}}

\nc{\Alice}{{\textsc{Alice}{}}}
\nc{\Bob}{{\textsc{Bob}}}

\nc{\bfO}{\mathbf{0}}

\nc{\proba}[1]{F}

\nc{\opn}[1]{\Op}
\nc{\sfinoo}[1]{\sfin(\Op,\Op)}
\nc{\om}[1]{\Om}

\nc{\restrict}{\upharpoonright}
\nc{\sgom}{\mathsf{S}_1(\Gamma,\Omega)}

\nc{\NNbar}{\overline{\w}^{\,\w}}
\nc{\lekap}{\le^\kappa_\kappa}
\nc{\rothkap}{[\kappa]^\kappa}
\nc{\Finkap}{\kappa^{<\kappa}}
\nc{\gakap}{\gamma_\kappa}
\nc{\wkap}{\w_\kappa}
\nc{\finkap}{\mathsf{Q}_\kappa}
\nc{\fbkap}{\fb_\kappa}
\nc{\fdkap}{\fd_\kappa}
\nc{\fpkap}{\fp_\kappa}
\nc{\ftkap}{\ft_\kappa}
\nc{\pkap}{P_\kappa}
\nc{\Gakap}{\Gamma_\kappa}
\nc{\U}[2]{U^{(#1)}_{#2}}
\nc{\V}[2]{V^{(#1)}_{#2}}
\nc{\W}[2]{W^{(#1)}_{#2}}
\nc{\subkap}{\sub^*_\kappa}
\nc{\Omkap}{\Omega_\kappa}
\nc{\Succ}{\mathrm{Succ}_\kappa}
\nc{\Opk}{\Opn_\kappa}
\nc{\Gak}{\Ga_\kappa}
\nc{\Omk}{\Om_\kappa}

\nc{\PK}{\op{P}(\kappa)}
\nc{\leskap}{\leq_\kappa^*}
\nc{\ZFC}{\mathsf{ZFC}}
\nc{\hurGEN}{\ufinGEN{\cO_\kappa}{\Gamma_\kappa}}
\nc{\ufinGEN}[2]{\mathsf{U}_{<\kappa}^\kappa(#1,#2)}
\nc{\sfinGEN}[2]{\mathsf{S}_{<\kappa}^\kappa(#1,#2)}
\nc{\soneGEN}[2]{\mathsf{S}_{1}^\kappa(#1,#2)}
\newcommand{\kk}{\kappa^\kappa}
\newcommand{\kbar}{\overline{\kappa}}

\newcommand{\rothGEN}{[\kappa]^\kappa}
\DeclareMathOperator{\rng}{rng}

\DeclareMathOperator{\height}{ht}
\DeclareMathSymbol{\mlq}{\mathord}{operators}{'134}
\DeclareMathSymbol{\mrq}{\mathord}{operators}{'42}
\let\oldenquote\enquote
\renewcommand{\enquote}[1]{\relax\ifmmode\mlq#1\mrq\else\oldenquote{#1}\fi}

\makeatletter
\let\orig@maketitle\maketitle
\renewcommand{\maketitle}{%%
  \begingroup
    \def\@addpunct##1{}%%
    \orig@maketitle
  \endgroup
}
\makeatother

\author[N.~Chapman]{Nick Chapman}
\address{Institut f\"ur Diskrete Mathematik und Geometrie, Technische Universit\"at Wien, Wiedner Hauptstrasse 8-10/104, 1040 Wien, Austria.}
\email{nick.steven.chapman@gmail.com}
\author[V.~Haberl]{Valentin Haberl}
\address{Institut f\"ur Diskrete Mathematik und Geometrie, Technische Universit\"at Wien, Wiedner Hauptstrasse 8-10/104, 1040 Wien, Austria.}
\email{valentin.haberl.math@gmail.com}
\urladdr{https://www.tuwien.at/mg/valentin-haberl/}
\author[M.~Pawlikowski]{Michał Pawlikowski}
\address{Faculty of Technical Physics, Information
Technology and Applied Mathematics,
Lodz University of Technology, Aleje Politechniki 8,
93-590 \L\'od\'z, Poland}
\email{michal-pawlikowski4@wp.pl}

\title[]{$\mathfrak{b}_\kappa$-scale sets in the higher Baire space}

\subjclass[2020]{Primary: 54A35, 03E35, 54D20.}
\keywords{$\mathfrak{b}_\kappa$-scale sets, higher Baire spaces, $\kappa$-Hurewicz spaces, almost disjoint coding forcing.}
\thanks{\begin{minipage}[t]{\textwidth}
The research of the first author was funded in whole by the Austrian Science Fund (FWF) [10.55776/PAT8484324]. \\
The research of the second author was funded in whole by the Austrian Science Fund (FWF) [10.55776/PAT5730424]. \\
The research of the third author was funded by the programme \enquote{FU\textsuperscript{2}N – Fundusz Udoskonalania Umiejętności Młodych Naukowców}, enhancing the scientific excellence of Lodz University of Technology (503/7-73-4-4/2025) and by the National Science Center, Poland under under the Weave-UNISONO call of the Weave programme, project \enquote{Set-theoretic aspects of topological selections} (2021/03/Y/ST1/00122).
\end{minipage}
}

\begin{document}

\begin{abstract}
We study properties of $\mathfrak{b}$-scale sets in the setting of higher descriptive set theory of an uncountable cardinal $\kappa = \kappa^{<\kappa}$. Such sets are classical examples of spaces separating the combinatorial covering properties of $\sigma$-compactness and the Hurewicz property. Our main contribution is showing that, consistently, this is no longer the case in the generalized setting: we show that under a suitable large cardinal assumption, it is consistent that there exists a $\mathfrak{b}_\kappa$-scale set 
that is a $\kappa$-union of $\kappa$-compact spaces. In the process, we show that every $\mathfrak{b}_\kappa$-scale set is productively Hurewicz, as well as all of its $\alpha$-th 
powers being $\kappa$-Hurewicz for every $\alpha < \kappa$.
\end{abstract}

\maketitle 

\section{Introduction}

Combinatorial covering properties such as the Hurewicz, Menger, and $\gamma$-properties~\cite{Menger2002, Hurewicz1926berEV, GN1982} are among the central notions studied in modern set-theoretic topology.
The primary topological spaces under investigation here are \emph{sets of reals}, i.e. topological spaces homeomorphic to subspaces of the Cantor space $\Cantor$.
Covering properties have also found applications in several areas, including forcing~\cite{ChReZd}, local properties of function spaces~\cite{Ark, Sak, Buk, GN1982}, products of topological spaces~\cite{SzeGO,AT}, Ramsey theory in algebra~\cite{Tsa, SzeColor}, and hyperspace theory~\cite{comenger, Kru}.

In the past few decades, increasing interest has sparked in studying generalizations of classical properties located in the uncountable setting one obtains by replacing the role of $\omega$ by an uncountable cardinal $\kappa$, usually together with the cardinal arithmetic assumption $\kappa = \kappa^{<\kappa}$. This is also increasingly true in set-theoretic topology, where natural analogues of these properties on subspaces of the \emph{higher} Cantor space $2^\kappa$ of uncountable weight are being studied.

In 2020, Korch and Weiss~\cite{KoWe} introduced natural analogues of the 
classical definitions in the uncountable setting and translated several classical results to this framework. However, they did not address analogues of the classical non-trivial examples of spaces satisfying different combinatorial covering properties. Such examples often serve to separate these properties and have hitherto received comparatively little attention.

A notable class of spaces serving this purpose for classical combinatorial covering properties are
\emph{$\mathfrak{b}$-scale sets}. They were first used by Bartoszyński and Shelah~\cite{BS01} to obtain a uniform ZFC example of non-$\sigma$-compact spaces satisfying the Hurewicz property, providing a counterexample to  a conjecture of Hurewicz.\footnotemark

\bcnj[Hurewicz]
Let $X$ be a separable metric space. Then $X$ is $\sigma$-compact if and only if $X$ is 
Hurewicz.
\ecnj

Since then, $\mathfrak{b}$-scale sets and related constructions have also found use 
in separating other combinatorial covering properties.
In~\cite{amsalem2026combinatorialcoveringpropertiesuncountable}, the third author along with Amsalem, Jarden, Szewczak, Tsaban, and Zdomskyy introduced the natural analogue of a $\mathfrak{b}$-scale set in $2^\kappa$, 
called a \emph{$\mathfrak{b}_\kappa$-scale set} for inaccessible 
cardinals $\kappa$ and proved that these sets satisfy the higher analogue of the Hurewicz
property. The fact that $\mathfrak{b}$-scale sets are not $\sigma$-compact follows essentially from the perfect set property; however, this argument does not\footnotemark\ carry over to $\mathfrak{b}_\kappa$-scale sets. This prompted the following conjecture.

\bcnj[\protect{\cite[Problem~8.2]{amsalem2026combinatorialcoveringpropertiesuncountable}}]
For $\kappa$ uncountable there consistently exists a $\mathfrak{b}_\kappa$-scale set that is a $
\kappa$-union of $\kappa$-compact spaces. 
\ecnj 
The conditions under which this conjecture fails were also studied by Alam and Chandra~\cite[Corollary 5.8]{alam2026selectionprinciplesscheepersdiagram}.
The aim of this paper is to prove this conjecture for strongly unfoldable\footnotemark\ cardinals $\kappa$. We show that any fixed ground model $\mathfrak{b}_\kappa$-scale set can be turned into a 
$K_\kappa$ space that is still a $\mathfrak{b}_\kappa$-scale set in the generic extension. 
In the process, we show that every $\mathfrak{b}_\kappa$-scale set is productively Hurewicz, as well as all of its $\alpha$-th 
powers being $\kappa$-Hurewicz for every $\alpha < \kappa$.
\footnotetext[1]{The conjecture had already earlier been disproven in ZFC by Just, Miller, Scheepers and Szeptycki \cite{JMSS1996}; however, their construction was not uniform in the sense that it contained a dichotomy argument involving the value of $\mathfrak{b}$.}
\footnotetext[2]{For the consistent failure of the $\kappa$-PSP on even closed subspaces of $2^\kappa$ see e.g.\ \cite{MR3235820}.}
\footnotetext[3]{In fact, any strengthening of weak compactness that can be made indestructible under a suitable forcing suffices.}

\section{Preliminary notions}
Let $\kappa$ be an infinite cardinal. A Hausdorff topological space is
\begin{itemize}
    \item \emph{$\kappa$-compact} if every open cover of the space has a subcover of cardinality less than $\kappa$;
    \item \emph{$\kappa$-Lindel\"{o}f} if it is $\kappa^+$-compact;
    \item \emph{$K_\kappa$} if it is a union of at most $\kappa$ many $\kappa$-compact spaces;
    \item \emph{$P_\kappa$} if the intersection of fewer than $\kappa$-many open subsets of $X$ is open.
\end{itemize}
 Observe that a $K_\w$ space is a $\sigma$-compact space.

By a \emph{space} we mean an infinite, Tychonoff $P_\kappa$-space. By a result of Sikorski~\cite[P.~127, (iv)]{MR40643} it follows that if $\kappa$ is regular, then each space is zero-dimensional.

Let $\cU$ be an open cover of a space $X$.
The family $\cU$ is \emph{essentially
	of size $\kappa$} if for all $\cV \in [\cU]^{<\kappa}$ we have $X \sm \Un \cV \neq \emptyset$.
The family $\cU$ is a \emph{$\gakap$-cover} of $X$ if it is a cover of $X$, has size $\kappa$, $X \notin \cU$, and the sets 
	$\set{U \in \cU}{x \notin U}$ have size less than $\kappa$ for all $x\in X$.
    By $\Gakap(X)$ we denote the class of all $\gakap$-covers of the space $X$.
We say that $X$ is \emph{$\kappa$-Hurewicz} if given any sequence $\seq{\cU_\alpha}{\alpha<\kappa}$, with $\cU_\alpha$ being essentially of size $\kappa$ for all $\alpha<\kappa$, there are $\cV_\alpha \in [\cU_\alpha]^{<\kappa}$ such that 
$\sset{\Un \cV_\alpha}{\alpha <\kappa} \in \Gakap(X)$.

Let $\kappa$ be an infinite regular cardinal, and let $\sset{X_i}{i \in I}$ be a family of spaces. The \emph{$\kappa$-product topology} on $\prod_{i  \in I} X_i$ is the one generated by the sets $\prod_{i \in I}U_i$ where $U_i\sub X_i$ are open for all $i \in I$ and $U_i= X_i$ for all but fewer than $\kappa$ many $i \in I$. 
From now on when we write a product of spaces it will be endowed with the $\kappa$-product
topology. Note that for finite products the $\kappa$-product topology coincides with the 
classic product topology. Furthermore the set $\prod_{i  \in I} X_i$ endowed with the 
$\kappa$-product topology is a Tychonoff, $P_\kappa$-space.
We call the space $2^\kappa$ endowed with the $\kappa$-product topology the \emph{$\kappa$-Cantor space}, which is the natural counterpart of $2^\w$. The basic sets in this space are of the form
\[
[s] \coloneqq \sset{x \in 2^\kappa}{x \restriction \dom(s) = s}
\]
for $s \in 2^{<\kappa}$.
In the paper we will restrict our investigation to spaces homeomorphic to subspaces of the 
$\kappa$-Cantor space.

By a \emph{set} with a topological property we mean a space homeomorphic to a subspace of $2^\kappa$ with this property.
We topologize $\PK$ by identifying subsets of $\kappa$ with their characteristic functions, viewed as elements of $2^\kappa$.
We identify each element $a \in \rothkap$ with its increasing enumeration, viewed as an element of the \emph{$\kappa$-Baire space} $\kappa^\kappa$ considered with the $\kappa$-product topology. We define with $\finkap \coloneqq [\kappa]^{<\kappa}$ the analogue of the rationals.

The topologies inherited from $2^\kappa$ and $\kappa^\kappa$ coincide on $\rothGEN$. Both the $\kappa$-Cantor space and the $\kappa$-Baire space are Tychonoff, $P_\kappa$ spaces that are zero-dimensional. If we assume that $\kappa^{<\kappa} = \kappa$, then the $\kappa$-Cantor space and the $\kappa$-Baire space have a base of size $\kappa$.  From now on we assume that $\kappa^{<\kappa} = \kappa$, and that $\kappa$ is uncountable and \emph{strongly inaccessible}, i.e, it is regular and $\card{2^\alpha}<\kappa$ for all $\alpha<\kappa$.
Below we list simple properties of the $\kappa$-product topology that we will need later.
Their proofs have been omitted, since they are trivial reformulation of proofs for 
the classic product topology.
\blem\label{lem:prod_of_closed_is_closed}
Let $\sset{X_i}{i \in I}$ be a family of spaces and 
let $A_i$ be a closed subset of $X_i$ for all $i \in I$. 
Then $\prod_{i \in I} A_i$ is a closed subset of 
$\prod_{i \in I} X_i$.
\elem 
\blem\label{lem:power_card}
Let $X$ be a space and let $A,B$ be sets such that 
$\card{A} = \card{B}$. 
Let $\varphi \colon A \to B$ be a bijection. Define a map $\Phi \colon X^A \to X^B$ by
$\Phi(x)(b) = x(\varphi^{-1}(b))$. Then $\Phi$ is a homeomorphism.
\elem
Given sets $A,B$ with $\card{A}=\card{B}$ and space $X$ we will call 
$\Phi$ in the above Lemma the \emph{canonical homeomorphism} between $X^A$ and $X^B$.
\blem\label{lem:powers_can_be_switched}
Let $X$ be a space and let $A,B$ be any sets. Then the spaces 
\bi 
\itm $(X^A)^B$;
\itm $(X^B)^A$;
\itm $X^{A \x B}$; and
\itm $X^{B \x A}$
\ei 
are homeomorphic.
\elem

\section{$\mathfrak{b}_\kappa$-scale sets and the $\kappa$-Hurewicz property}

We begin by introducing $\mathfrak{b}_\kappa$-scale sets,  which we regard as subspaces of a space $\mathcal{Z}_\kappa$ homeomorphic to $2^\kappa$. The main goal of this section is to show that the power $Y^\alpha$ of any $\mathfrak{b}_\kappa$-scale set $Y$ is $\kappa$-Hurewicz for all $\alpha < \kappa$. This result is an important ingredient for the consistency of the existence of a $\mathfrak{b}_\kappa$-scale set that is $K_\kappa$.  Furthermore, we show that $\mathfrak{b}_\kappa$-scale sets are productively $\kappa$-Hurewicz if $\kappa$ is a weakly compact cardinal. We aim to provide a largely self-contained presentation. 

For functions $a, b \in \rothkap$ define \[[a \leq b] \coloneqq \sset{\alpha \in \kappa}{a(\alpha) \leq b(\alpha)}\]
and \[[a>b] \coloneqq \sset{\alpha \in \kappa}{a(\alpha)> b(\alpha)}.\] 
We write
\be 
\item $a \leskap b$ if the set $[a>b]$ is of size less than $\kappa$; and
\item $a \leq^\kappa_\kappa b$ if the set $[a \leq b]$ is of size $\kappa$.
\ee 
A set $A\sub\rothkap$ is \emph{$\leskap$-bounded} if there is a function $b\in\rothkap$ such that $a\leskap b$ for all $a\in A$.
Let $\mathfrak{b}_\kappa$ be the minimal cardinality of an $\leskap$-unbounded subset of $\rothkap$.
The value of $\mathfrak{b}_\kappa$ does not change if we consider its counterpart in $\kappa^\kappa$ instead of $\rothkap$.
A set $X = \sset{x_\alpha}{\alpha<\mathfrak{b}_\kappa} \sub \rothkap$ is a \emph{$\mathfrak{b}_\kappa$-scale} if $X$ is $\leskap$-unbounded and $x_\alpha \leskap x_\beta$ for all $\alpha< \beta<\mathfrak{b}_\kappa$.
It can be shown, that $\mathfrak{b}_\kappa$-scales exist in ZFC. 
The combinatorial structure of these sets shows that $\mathfrak{b}_\kappa$ is a regular cardinal and $\kappa<\mathfrak{b}_\kappa$. 
A set of the form $X \cup \finkap$, where $X$ is a $\mathfrak{b}_\kappa$-scale is called \emph{$\mathfrak{b}_\kappa$-scale set}.

Let $\overline{\kappa} = \kappa \cup \{\infty\}$, where $\alpha<\infty$ for all $\alpha<\kappa$. A set $A \sub \kbar$ is open if $A \sub \kappa$, or $A = G \cup \{\infty\}$, for some $G \sub \kappa$, with $\card{\kappa \sm G}<\kappa$. Let $\mathcal{Z}_\alpha \sub \kbar^\alpha$ be the set of all non-decreasing functions, such that for each $f \in \mathcal{Z}_\alpha$, if $f(\beta)<\kappa$ then $f(\beta)<f(\gamma)$ for each $\gamma \in (\beta, \alpha)$. \footnote{Hence every function in $\mathcal{Z}_\alpha$ is strictly increasing up to attaining the value $\infty$.}

Let $\alpha\le\kappa$. By $[\kappa]^{\leq \alpha}$ we denote the subspace of $2^\kappa$ consisting of all subsets of $\kappa$ of cardinality less or equal to $\alpha$. In particular 
$[\kappa]^{\leq \kappa} = 2^\kappa$.
\blem\label{lem:different_face_of_kappa_Cantor}
Let $\alpha\le\kappa$. Define a map $F \colon \mathcal{Z}_\alpha \to [\kappa]^{\leq \alpha}$
by $F(f) = f[\alpha] \sm \{\infty\}$. Then $F$ is a homeomorphism. 
\elem
\begin{proof} 
Clearly $F$ is a bijection. 
We prove that $F$ is continuous. Fix $f \in \mathcal{Z}_\alpha$ and let 
$U \sub [\kappa]^{\leq \alpha}$ be a basic neighborhood of $F(f)$. 
There is $\xi<\kappa$ such that 
\[
U = \sset{y \in [\kappa]^{\leq \alpha}}{y(\gamma) = F(f)(\gamma) \text{ for all } \gamma<\xi}.
\]
Let $a \coloneqq F(f)^{-1}[\{1\}]$ and let $\beta \leq \alpha$ be the order of $a$.
Let $\lambda' \coloneqq \sup_{\delta<\beta} f(\delta)$ and 
let $\lambda = \max \{\xi, \lambda'\}$.
Observe that $\beta\le\lambda'$. Now we consider three cases:
\be 
\item If $\beta < \alpha$ then
let \[
V \coloneqq \sset{g \in \mathcal{Z}_\alpha}{g(\delta) = f(\delta) \text{ for all } \delta < \beta \text{ and } g(\beta) \ge \lambda+1}.
\]
Observe that $V$ is an open neighborhood of $f$.
We show that $F[V] \sub U$. Take $g \in V$. Observe that $F(g)(\delta) = F(f)(\delta)$
for all $\delta < \lambda'$. Fix $\delta \in (\lambda', \xi)$.
Observe that $F(f)(\delta) = 0$. 
Since $g(\beta) > \lambda \ge \xi$, it follows that  
$F(g)(\delta) = 0 = F(f)(\delta)$. 
It remains to show that $F(g)(\lambda') = F(f)(\lambda')$.

If $F(f)(\lambda') = 0$ then 
$g(\delta) = f(\delta) < \lambda'$ for all $\delta<\beta$. Since $g(\beta) > \lambda '$, it follows that  $F(g)(\lambda') = 0 = F(f)(\lambda')$

If $F(f)(\lambda') = 1$, then there exists $\beta'<\beta$ such that 
$f(\beta') = \lambda'$. Since $\beta'<\beta$, we have $g(\beta') = f(\beta')=\lambda'$, thus
$F(g)(\lambda')=1=F(f)(\lambda')$.
Consequently $F(g) \in U$.
\item If $\beta = \alpha < \kappa$ then let 
\[
V \coloneqq \sset{g \in \mathcal{Z}_\alpha}{g(\delta) = f(\delta) \text{ for all } \delta < \beta}.
\]
Observe that $V$ is an open neighborhood of $f$.
We show that $F[V] \sub U$. Take $g \in V$. Observe that $\dom(g) = \dom(f) = \alpha$ and 
$g(\delta) = f(\delta)$ for all $\delta<\alpha$, thus $f=g$. It follows that $F(f)(\delta) = F(g)(\delta)$ for all $\delta<\xi$, thus $F(g) \in U$
\item 
If $\beta = \alpha = \kappa$ then let 
\[
V \coloneqq \sset{g \in \mathcal{Z}_\alpha}{g(\delta) = f(\delta) \text{ for all } \delta < \xi}.
\]
We show that $F[V] \sub U$. Take $g \in V$. Observe that $\lambda' \ge \xi$. Since 
$F(f)(\delta) = F(g)(\delta)$ for all $\delta<\lambda'$, it follows that $F(g) \in U$.
\ee 
Thus $F$ is continuous at $f$. Since we have taken arbitrary $f \in \mathcal{Z}_\alpha$, it
follows $F$ is continuous.

Now we show that $F$ is open. Take $U$ to be an open basic set in $\mathcal{Z}_\alpha$.
Then there exist $\xi < \kappa$, $x \in \kappa^{\xi}$, $\nu \in [\xi, \kappa)$ and $\lambda \in \kappa$ such that 
\[
U = \sset{g \in \mathcal{Z}_\alpha}{g(\delta) = x(\delta) \text{ for all } \delta \in \xi \cap \alpha \text{ and } g(\delta) \ge \lambda \text{ for all } \delta \in [\xi, \nu) \cap \alpha}.
\]
Let $x' = x \cup \sset{\langle\gamma, \infty\rangle}{\gamma \in [\xi, \alpha)}$
and let $\beta = \sup_{\delta<\xi} x(\delta)$.
Then
\[
F[U] = \sset{y \in [\kappa]^{\leq \alpha}}{y(\delta) = F(x')(\delta) \text{ for all } \delta<\beta \text{ and } y(\delta) = 0 \text{ for all } \delta \in [\beta, \lambda)}.
\]
Clearly $F[U]$ is an open set. Thus $F$ is open.
\end{proof} 

By the above lemma, we may use $\finkap$ and $F(\finkap)$ interchangeably. Moreover, we can identify $\mathfrak{b}_\kappa$-scale sets as subspaces of $\mathcal{Z}_\kappa \approx 2^\kappa$.

\blem\label{lem:weak_Tychonoff} 
Let $\alpha<\kappa$ be an ordinal number. Then 
$\overline{\kappa}^\alpha$ is $\kappa$-compact.
\elem
\begin{proof} 
Let $\cU$ be an open cover of $\overline{\kappa}^\alpha$. Without loss of generality we may assume that $\card{\cU}\geq \kappa$ and that $\cU$ is closed with respect to taking unions of less than $\kappa$ many members. Let $p \in \overline{\kappa}^\alpha$ be defined as $p(\delta) = \infty$ for all $\delta<\alpha$. Let $A \sub \alpha$. By $p_A$ we denote the function 
$p \upharpoonright A$. Let $\lambda \coloneqq |2^\alpha|$.

Now we will define a family $\sset{U_\beta}{\beta < \lambda} \sub \cU$ and an strictly increasing sequence $\seq{\gamma_\beta}{\beta<\lambda}$ of ordinals smaller than $\kappa$ such that 
for each $A \sub \alpha$, for each $\beta<\lambda$, and for all $x \in \overline{\kappa}^\alpha$ if 
\[
x(\delta) < \gamma_\beta \text{ for all } \delta \in A \text{ and } x(\delta) \ge \gamma_{\beta+1} \text{ for all } \delta \in \alpha \sm A,
\] then
$x \in U_{\beta+1}$ and if $x(\delta) \ge \gamma_0$ for all $\delta<\alpha$ 
then $x \in U_0$.

Suppose that we have already constructed the family 
$\sset{U_\beta}{\beta < \lambda}$ and the sequence 
$\seq{\gamma_\beta}{\beta<\lambda}$. Define $\gamma \coloneqq \sup_{\beta<\lambda} \gamma_\beta$. Since $\kappa$ is strongly
inaccessible, it follows that $\gamma<\kappa$. Observe that the family 
$\sset{U_\beta}{\beta < \lambda}$ is an open cover of $\overline{\kappa}^\alpha \sm [0,\gamma)^\alpha$.
Indeed take any $x \in \overline{\kappa}^\alpha \sm [0, \gamma)^\alpha$. 
Let $A \coloneqq \sset{\delta <\alpha}{x(\delta) < \gamma}$. 
Since $\cof(\lambda)>\alpha$ it follows that 
there exists $\beta<\lambda$ such that $x(\delta)<\gamma_\beta$ for all $\delta \in A$.
Observe that $x(\delta) \ge \gamma_\beta$ for all $\delta \in \alpha \sm A$. Thus 
$x \in U_{\beta+1}$. Define $\cV' \coloneqq \sset{U_\beta}{\beta<\lambda}$. 
Now since $\kappa$ is strongly inaccessible, it follows that 
$\card{[0, \gamma)^\alpha}<\kappa$, thus there is $\cV'' \sub \cU$
with $\card{\cV''}<\kappa$ such that $\cV''$ is an open cover of 
$[0, \gamma)^\alpha$. Define 
$\cV \coloneqq \cV' \cup \cV''$. Clearly $\cV \sub \cU$ 
is an open cover of $\overline{\kappa}^\alpha$
and $\card{\cV}<\kappa$.

We begin by defining $\gamma_0$ and $U_0$.
Since $p \in \overline{\kappa}^\alpha$, there exists $U_{0} \in \cU$ such that $p \in U_{0}$. Thus there exists $\gamma_0<\kappa$ such that 
\[
\sset{x \in \overline{\kappa}^\alpha}{x(\delta) \ge \gamma_0 \text{ for all } \delta <\alpha} \sub U_0.
\]
Clearly for all $x \in \overline{\kappa}^\alpha$, such that $x(\delta) \ge \gamma_0$ for all 
$\delta<\alpha$, we have that $x \in U_0$.
Now if $\beta$ is a limit ordinal, then define 
$\gamma_\beta \coloneqq \sup_{\delta<\beta} \gamma_\delta + 1$ and 
$U_\beta \coloneqq \Un_{\delta<\beta} U_\delta$. 
Now suppose we have defined $\gamma_{\beta}$ for some $\beta \geq 0$.
Let $A \sub \alpha$ and let $x \in [0, \gamma_\beta)^A$.
Then there exists $\U{A}{x} \in \cU$ such that $x \cup p_{\alpha \sm A}\in \U{A}{x}$. 
Then there exists $\gamma_{\beta+1, x} \in (\gamma_\beta, \kappa)$ such that
\[
\sset{y \in \overline{\kappa}^\alpha}{y(\delta) = x(\delta) \text{ for all } \delta \in A \text{ and } y(\delta) \ge \gamma_{\beta+1, x} \text{ for all } \delta \in \alpha \sm A} \sub \U{A}{x}.
\]
Observe that 
$\card{[0, \gamma_\beta)^{A}} = \card{(\gamma_\beta)^{A}}$.
Since $\kappa$ is strongly inaccessible, it follows that 
$\card{(\gamma_\beta)^{A}}<\kappa$.
Define
\[
\gamma_{\beta+1, A}  \coloneqq \sup_{x \in (\gamma_\beta)^A} \gamma_{\beta+1, x} \text{ and }
\U{A}{\beta+1} = \Un_{x \in (\gamma_\beta)^A} \U{A}{x} \in \cU.
\]
Since $\kappa$ is strongly inaccessible, it follows that $\gamma_{\beta+1, A}<\kappa$ for all 
$A \subseteq \alpha$ and consequently $\gamma_{\beta+1} \coloneqq \sup_{A \subseteq \alpha} \gamma_{\beta+1, A}<\kappa$. Observe that $\gamma_{\beta+1} > \gamma_\beta$. Define  
$U_{\beta+1} \coloneqq \Un_{A \in \op{P}(\alpha)} \U{A}{\beta+1}$. Since $\kappa$ is strongly 
inaccessible, it follows that $\card{\op{P}(\alpha)}<\kappa$, thus $U_{\beta+1} \in \cU$.

Now let $A \sub \alpha$ and let $\beta<\lambda$.
Take $x \in \overline{\kappa}^\alpha$ such that 
\[
x(\delta) < \gamma_\beta \text{ for all } \delta \in A \text{ and } x(\delta) \ge \gamma_{\beta+1} \text{ for all } \delta \in \alpha \sm A.
\] 
By the construction $x \in \U{A}{x \upharpoonright A} \sub U_{\beta+1}$.
This finishes the construction.
\end{proof} 
\blem\label{lem:Z_alpha_is_closed}
Let $\alpha<\kappa$ be an ordinal. 
Then $\mathcal{Z}_\alpha$ is a closed subset of $\kbar^\alpha$.
\elem 
\begin{proof} 
Let $x \in \kbar^\alpha \setminus \mathcal{Z}_\alpha$. We consider two cases:
\be 
\itm The function $x$ is not non-decreasing. Then there exist $\beta, \gamma \in \alpha$
with $\beta<\gamma$ such that $x(\beta) > x(\gamma)$. If $x(\beta) = \infty$ then the set 
\[
\sset{y \in \kbar^\alpha}{y(\beta) \ge x(\gamma)+1 \text{ and } y(\gamma) = x(\gamma)}
\]
is an open neighborhood of $x$ contained within $\kbar^\alpha \sm \mathcal{Z}_\alpha$.

If $x(\beta)<\kappa$, then the set 
\[
\sset{y \in \kbar^\alpha}{y(\beta) = x(\beta) \text{ and } y(\gamma) = x(\gamma)}
\]
is an open neighborhood of $x$ contained within $\kbar^\alpha \sm \mathcal{Z}_\alpha$.
\itm There exist $\beta, \gamma \in \alpha$ with $\beta<\gamma$ 
such that $x(\beta)<\kappa$ and $x(\beta) = x(\gamma)$. Then the set 
\[
\sset{y \in \kbar^\alpha}{y(\beta) = x(\beta) \text{ and } y(\gamma) = x(\gamma)}
\]
is an open neighborhood of $x$ contained within $\kbar^\alpha \sm \mathcal{Z}_\alpha$.
\ee
Thus the set $\kbar^\alpha \sm \mathcal{Z}_\alpha$ is open and $\mathcal{Z}_\alpha$ is closed.
\end{proof} 

We recall the following three simple facts about compact spaces that can be easily translated to the uncountable setting. 

\blem\label{lem:closed_subset_of_compact_is_compact}
Let $X$ be a $\kappa$-compact space and let $F \sub X$ be a 
closed set. Then $F$ is $\kappa$-compact.
\elem 
\begin{proof} 
Let $\cU$ be an open cover of $F$. Then 
$\cU \cup \{X \sm F\}$ is an open cover of $X$. Since $X$ is 
$\kappa$-compact, there exists $\cV \sub \cU \cup \{X \sm F\}$
such that $\card{\cV}<\kappa$ and $\cV$ is an open cover of 
$X$. See that then $\cV \sm \{X \sm F\}$ is an open cover of 
$F$ of cardinality less than $\kappa$.
\end{proof} 
\blem\label{lem:compact_is_closed}
Let $X$ be a space and $F \sub X$ be a 
$\kappa$-compact set. Then $F$ is closed in $X$.
\elem 
\begin{proof} 
It suffices to show that $X \sm F$ is open. We may assume that both
$F$ and $X \setminus F$ are non-empty sets.  
Take any $x \in X \sm F$ and let $y \in F$.  
Since $X$ is Hausdorff, there exist $U_y$ and $V_y$ such that
$x \in U_y, y \in V_y$, and $U_y \cap V_y = \emptyset$. 
See that $\sset{V_y}{y \in F}$ is an open cover of $F$.
Since $F$ is $\kappa$-compact, there exists 
$\cV' \sub  \sset{V_y}{y \in F}$ such that 
$\card{\cV'}<\kappa$ and $\cV'$ is an open cover of $F$. Hence, there are $\alpha < \kappa$ and $F' \coloneqq \sset{y_i}{i < \alpha} \subseteq F$ such that $\cV' = \sset{V_{y_i}}{i < \alpha}$. Since $\card{F'}<\kappa$, 
$\bigcap_{y \in F'} U_y$ is an open set containing $x$ and 
$\bigcap_{y \in F'} U_y \sub X \sm F$. Thus $X \sm F$ is open.
\end{proof} 

\blem\label{lem:image_of_compact_is_compact}
Let $X$ be a $\kappa$-compact space and let 
$f \colon X \to Y$ be continuous function onto $Y$. 
Then $Y$ is $\kappa$-compact.
\elem 
\begin{proof} 
Let $\cU$ be an open cover of $Y$ and define 
$\cV = \sset{f^{-1}(U)}{U \in \cU}$. Then $\cV$ is an 
open cover of $X$. Since $X$ is $\kappa$-compact, there 
exists $\cV' \sub \cV$ with $\card{\cV'}<\kappa$ such that 
$\cV'$ is an open cover of $X$. Let 
$\cU' = \sset{U \in \cU}{f^{-1}(U) \in \cV'}$. Then 
$\cU'$ is an open cover of $Y$ and $\card{\cU'}<\kappa$.
\end{proof}
\blem\label{lem:k_compact_subsets_of_Baire_are_Bounded}
Let $X \sub \kk$ be a $\kappa$-compact space. 
Then there exists $g \in \rothkap$ such that
$f \leq g$ for all $f \in X$.
\elem
\begin{proof}
Fix $\alpha < \kappa$. Observe that the family 
\[
\sset{U_\beta}{\beta<\kappa}, \quad \text{where} \quad U_\beta = \sset{f \in X}{f(\alpha) = \beta} 
\]
is an open cover of $X$. Since $X$ is $\kappa$-compact, there exists $\beta_\alpha<\kappa$
such that $\Un_{\gamma<\beta_\alpha} U_\gamma = X$, i.e. $f(\alpha) \le \beta_\alpha$ for 
each $f \in X$. Define $g$ recursively as follows:
Set $g(0) \coloneqq \beta_0$ and for each $\alpha<\kappa$ such that $g(\beta)$ have been defined for all $\beta<\alpha$, set $g(\alpha) = \max\{\sup_{\beta<\alpha} g(\beta), \beta_\alpha\} + 1$. Then $g \in \rothkap$ and $f(\alpha) \le g(\alpha)$ for all $\alpha<\kappa$ and every $f \in X$. 
\end{proof}
\blem\label{lem:e_is_cont}
Let $\alpha, \xi<\kappa$. Let $e_\xi \colon (\mathcal{Z}_\xi)^\alpha \to (\mathcal{Z}_\kappa)^\alpha$ be defined by setting for all $\beta <\alpha$
\[
e_\xi(s)(\beta)(\delta) \coloneqq 
\begin{cases}
s(\beta)(\delta), \quad \text{for } \delta <\xi; \\
\infty, \quad \text{for }\delta \ge \xi 
\end{cases}.
\]
Then $e_\xi$ is continuous.
\elem 
\begin{proof} 
Take any 
$x \in (\mathcal{Z}_\xi)^\alpha$ and let
$U$ be an open neighborhood of $e_\xi(x)$. Without loss of generality we may
assume that $U$ is a basic set. Thus $U = \prod_{\beta<\alpha} U_\beta$
where $U_\beta$ is an open subset of $\mathcal{Z}_\kappa$ for all $\beta<\alpha$.
Then $e_\xi(x)(\beta) \in U_\beta$
for all $\beta<\alpha$. 
Fix $\beta<\alpha$ and let $A_\beta \coloneqq \sset{\delta <\kappa}{e_\xi(x)(\beta)(\delta) < \kappa}$. Observe that $A_\beta \sub \xi$.
Then there exists $\gamma_\beta<\kappa$ such that 
\[
\sset{y \in \mathcal{Z}_\kappa}{y(\delta) = e_\xi(x)(\beta)(\delta) \text{ for all } \delta \in A_\beta \text{ and } y(\delta) \ge \gamma_\beta \text{ for all } \delta \in \xi \sm A_\beta} \sub U_\beta.
\]
Define 
\[
V_\beta \coloneqq \sset{y \in \mathcal{Z}_\xi}{y(\delta) = e_\xi(x)(\beta)(\delta) \text{ for all } \delta \in A_\beta \text{ and } y(\delta) \ge \gamma_\beta \text{ for all } \delta \in \xi \sm A_\beta}.
\]
Observe that if $y \in V_\beta$, then 
$e_\xi(y)(\beta) \in U_\beta$. Indeed take any $y \in V_\beta$. Then 
$e_\xi(y)(\beta)(\delta) = e_\xi(x)(\beta)(\delta)$ for all $\delta \in A_\beta$ and 
$e_\xi(y)(\beta)(\delta) \ge \gamma_\beta$ for all $\delta \in \xi \sm A_\beta$, hence
$e_\xi(y)(\beta) \in U_\beta$.

Let $V = \prod_{\beta<\alpha} V_\beta$. 
Then $V$ is an open subset of 
$(\mathcal{Z}_\xi)^\alpha, x \in V$ and
$e_\xi[V] \sub U$. Indeed take any $x' \in V$. Then 
$e_\xi(x')(\beta) \in V_\beta$ for all $\beta<\alpha$, thus  
\[
e_\xi(x') \in \prod_{\beta<\alpha} V_\beta \sub \prod_{\beta<\alpha} U_\beta = U
\]
and it follows that $e_\xi[V] \sub U$. Thus $e_\xi$ is continuous at $x$. Since $x$ was 
taken to be arbitrary, it follows that $e_\xi$ is continuous. 
\end{proof}

We generalize the so-called \emph{Two Worlds Lemma} from the countable case, see~\cite[Lemma~13]{MR2176030}. It is particularly useful to establish productive covering properties of scale sets.

\blem[Two Worlds Lemma]\label{lem:TWL} 
Let $A$ be any set with $\card{A}<\kappa$ and let 
$Y$ be such that 
\[
\finkap^A \sub Y \sub (\mathcal{Z}_\kappa)^A.
\]
Then for every continuous 
$f \colon Y \to \kappa^\kappa$ 
there exists a non-decreasing function $h \in \kk$ such that 
for each $y \in Y$ and for all $\xi < \kappa$ we have: 
\[
\text{If} \enskip y(a)(\xi) \ge h(\xi) \text{ for each } a \in A \text{, then } f(y)(\xi) \leq h(\xi). 
\]
\elem
\begin{proof} 
Let $\alpha \coloneqq \card{A}<\kappa$ and let $\varphi \colon (\mathcal{Z}_\kappa)^A \to (\mathcal{Z}_\kappa)^\alpha$ 
be the canonical homeomorphism between $(\mathcal{Z}_\kappa)^A$ and $(\mathcal{Z}_\kappa)^\alpha$.
Clearly 
\[
\finkap^\alpha=\varphi[\finkap^A] \sub \varphi[Y] \sub \varphi[(\mathcal{Z}_\kappa)^A] = (\mathcal{Z}_\kappa)^\alpha.
\]
Take continuous $f \colon Y \to \kappa^\kappa$ and fix $\xi<\kappa$.
Define
\[K_{\xi} = \sset{y \in \finkap^\alpha}{y(\beta)(\eta) = \infty \text{ for all } \eta \ge \xi \text{ and all } \beta < \alpha}.\] 
Let $e_\xi$ be defined like in Lemma~\ref{lem:e_is_cont}.
Then $e_\xi$ is continuous. Observe that 
\[K_\xi = \sset{e_\xi(s)}{s \in (\mathcal{Z}_{\xi})^\alpha}.\] 
Indeed it is easy to see that $e_\xi(s) \in K_\xi$ for all $s \in (\mathcal{Z}_\xi)^\alpha$. Now take any $y \in K_\xi$. Then $y'(\beta) \coloneqq y(\beta) \upharpoonright \xi \in \mathcal{Z}_\xi$ for all $\beta<\alpha$, thus $y' \in (\mathcal{Z}_\xi)^\alpha$. 
See that $e_\xi(y')(\beta) = y(\beta)$ for all $\beta<\alpha$, thus $e_\xi(y') = y$ and $y \in \sset{e_\xi(s)}{s \in (\mathcal{Z}_\xi)^\alpha}$.

Observe that by Lemma~\ref{lem:prod_of_closed_is_closed} the set $(\mathcal{Z}_\xi)^\alpha$ is a closed subset of $(\kbar^\xi)^\alpha$ and by Lemma~\ref{lem:powers_can_be_switched} 
$(\kbar^\xi)^\alpha$ is homeomorphic to 
$\kbar^{\alpha \cdot \xi}$. Since $\alpha \cdot \xi<\kappa$, 
by Lemma~\ref{lem:weak_Tychonoff}, the space $(\kbar^\xi)^\alpha$ is $\kappa$-compact. 
Then by Lemma~\ref{lem:closed_subset_of_compact_is_compact}, we have that 
$(\mathcal{Z}_\xi)^\alpha$ is $\kappa$-compact. Now by  Lemmata~\ref{lem:image_of_compact_is_compact} and~\ref{lem:e_is_cont},
it follows that $K_\xi$ is $\kappa$-compact. 
Let $f' \coloneqq f \circ \varphi^{-1}$.
Again by 
Lemma~\ref{lem:image_of_compact_is_compact} the space $f'[K_\xi]$ is $\kappa$-compact. 
By Lemma~\ref{lem:k_compact_subsets_of_Baire_are_Bounded}
there exists $h_0 \in \rothkap$ such that 
$f'(y) \leq h_0$ for all $y \in K_\xi$. For each $\xi<\kappa$ let 
\[
O_\xi = \sset{x \in \kappa^\kappa}{x(\xi) \leq h_0(\xi)}.
\] 
Then $f'[K_\xi] \sub O_\xi\sub \kappa^\kappa$, thus there exists a clopen $U_\xi$ such that $K_\xi \sub U_\xi \sub (\mathcal{Z}_\kappa)^\alpha$ and $f'[U_\xi] \sub O_\xi$.

Now we will prove that for each $\xi<\kappa$, there exists 
$h_1(\xi)$ such that for all 
$x \in (\mathcal{Z}_\kappa)^\alpha$, if 
$x(\beta)(\xi)>h_1(\xi)$ for all $\beta<\alpha$, then $x \in U_\xi$. Fix
$\xi<\kappa$. Since 
$K_\xi = \sset{e_\xi(s)}{s \in (\mathcal{Z}_\xi)^\alpha}$, 
it follows that for each $\beta<\alpha$ and for each $s \in (\mathcal{Z}_\xi)^\alpha$, there exists a basic 
neighborhood $U_{\beta}(s)$ of $e_\xi(s)(\beta)$ such that 
\[
U(s) \coloneqq \prod_{\beta < \alpha} U_{\beta}(s) \sub U_\xi.
\]
Observe that there exist $w(s) \leq \xi, \nu(s) \in [w(s), \kappa)$ and 
$\eta(s) \in \kappa$ such that
\[
U_{\beta}(s)=\sset{y \in \mathcal{Z}_\kappa}{y(\delta) = e_\xi(s)(\beta)(\delta) \text{ for all } \delta < w(s) \text{ and } y(\delta) \ge \eta(s) \text{ for all } \delta \in [w(s), \nu(s))}.
\] 
Observe that 
$\sset{U(s)}{s \in (\mathcal{Z}_\xi)^\alpha}$ is a cover of $K_\xi$. Since $K_\xi$ is $\kappa$-compact, there exists 
$S \sub (\mathcal{Z}_\xi)^\alpha$ with $\card{S}<\kappa$, such that 
$\sset{U(s)}{s \in S}$ is an open cover of $K_\xi$. Let 
\[
h_1(\xi) = \sup \sset{\eta(s)}{s \in S} +1<\kappa.
\]
Now pick any $x \in (\mathcal{Z}_\kappa)^\alpha$
such that $x(\beta)(\xi)>h_1(\xi)$ for all $\beta<\alpha$. 
For each $\beta<\alpha$ define $s'(\beta) = x(\beta) \upharpoonright \xi$. 
Then
$e_\xi(s') \in K_\xi$, thus $e_\xi(s') \in U(s)$ for some $s \in S$. 
Fix $\beta<\alpha$ and observe that $x(\beta)(\delta) = e_\xi(s')(\beta)(\delta)$ for all 
$\delta < \xi$. Since $w(s) \leq \xi$, it follows that \[x(\beta)(\delta) = e_\xi(s')(\beta)(\delta)=e_\xi(s)(\beta)(\delta)\] for all $\delta<w(s)$.
Furthermore
$x(\beta)(\delta) = e_\xi(s')(\beta)(\delta) \geq \eta(s)$ for all 
$\delta \in [w(s), \xi)$.
Since 
\[
x(\beta)(\delta) \geq x(\beta)(\xi) > h_1(\xi) \ge \eta(s)
\] 
for all $\delta \in [\xi,\nu(s))$, it follows that $x(\beta) \in U_\beta(s)$.
Therefore $x \in U(s) \sub U_\xi$.

Let $h(\xi) = \max \{h_0(\xi), h_1(\xi)\}+1$.
Now we verify, that $h$ satisfies the assertion. Let $y \in Y$ and let $\xi<\kappa$. Assume that 
$y(a)(\xi) \geq h(\xi)$ for all $a \in A$. Then $\varphi(y)(\beta)(\xi) \ge h(\xi)$ for all 
$\beta<\alpha$. Observe that
$\varphi(y)(\beta)(\xi)>h_1(\xi)$ for all $\beta<\alpha$, thus $\varphi(y) \in U_\xi$. Since $\varphi(y) \in U_\xi$, it follows that $f'(\varphi(y)) \in O_\xi$.
thus $f'(\varphi(y))(\xi) \leq h_0(\xi)<h(\xi)$.
Since $f'(\varphi(y)) = f(\varphi^{-1}(\varphi(y))) = f(y)$, we have $f(y)(\xi) \leq h_0(\xi)<h(\xi)$.
\end{proof}

In order to prove the main result of this section, we use the following two auxiliary results from~\cite{amsalem2026combinatorialcoveringpropertiesuncountable}. 

\blem[\protect{\cite[Lemma 6.12]{amsalem2026combinatorialcoveringpropertiesuncountable}}]
\label{lem:kappa_boundedness_char}
	Let $Y \sub \rothkap$.
	The following assertions are equivalent:
	\be 
	\item The set $Y$ is $\leskap$-bounded;
	\item There is $s \in \rothkap$ such that for each $a \in Y$ there is $\alpha_0<\kappa$ with 
	\[
	a \cap [s(\alpha), s(\alpha+1)) \neq \emptyset
	\]
	for all $\alpha \in (\alpha_0, \kappa)$.
	\ee
\elem
\bprp[\protect{\cite[Proposition 3.1]{amsalem2026combinatorialcoveringpropertiesuncountable}}]
\label{prp:H_char}
Let $X$ be a space. Then $X$ is $\kappa$-Hurewicz if and only if $X$ is $\kappa$-Lindel\"{o}f and each continuous image of $X$ into $\rothkap$ is $\leskap$-bounded. 
\eprp
\bthm \label{b_k-scale set and k-Hurewicz}
Let $\alpha<\kappa$ and $S = \sset{s_\beta}{\beta<\mathfrak{b}_\kappa}$
be a $\mathfrak{b}_\kappa$-scale. Assume that $\card{\lambda^{<\kappa}}<\mathfrak{b}_\kappa$ for all $\lambda<\mathfrak{b}_\kappa$. Then 
$(S \cup \finkap)^\alpha$ is $\kappa$-Hurewicz.
\ethm  
\begin{proof} 
Fix a continuous function $f \colon (S \cup \finkap)^\alpha \to \rothkap$. For $\gamma<\mathfrak{b}_\kappa$ define 
\[
S_\gamma = \sset{s_\beta}{\beta<\gamma}.\]
For each 
$\gamma<\mathfrak{b}_\kappa, A \sub \alpha$ and $z \in S_\gamma^A$ define map $f_{z, \gamma, A} \colon (S \cup \finkap)^{\alpha \sm A}\to \kappa^\kappa$ as follows
\[
f_{z, \gamma,A}(y) = f(z \cup y).
\] 
Using Lemma~\ref{lem:TWL} for
the function $f_{z, \gamma, A}$ and the set $\alpha \sm A$, we have a non-decreasing $h_{z, \gamma, A} \in \kk$
such that for all $y \in (S \cup \finkap)^{\alpha \sm A}$ and for all $\xi<\kappa$ we have:
\[
\text{ If } y(\beta)(\xi) \geq h_{z, \gamma, A}(\xi) \text{ for all } \beta \in \alpha \sm A \text{, then } f_{z, \gamma, A}(y)(\xi) \leq h_{z, \gamma, A}(\xi).
\]
Let $\nu_{z, \gamma, A} < \mathfrak{b}_\kappa$ be such that the set $I_{z, \gamma, A} \coloneqq [s_{\nu_{z, \gamma, A}}>h_{z, \gamma, A}]$ is unbounded in $\kappa$, i.e., $I_{z, \gamma, A} \in \rothkap$. Let
\[
\gamma' = \sup\set{\nu_{z, \gamma, A}}{A \sub \alpha, z \in (S_\gamma \cup \finkap)^A}+1
\]
for any $\gamma<\mathfrak{b}_\kappa$.

Now we define an increasing sequence $\seq{\gamma_\delta}{\delta<\kappa}$ as follows:
Let $\gamma_0 = 1$. If $\delta$ is a limit ordinal, then define $\gamma_{\delta} = \sup_{\delta<\lambda} \gamma_{\delta}$.  Now suppose we have defined $\gamma_\delta$ for some $\delta<\mathfrak{b}_\kappa$. Then define 
$\gamma_{\delta + 1} = \max\{\gamma_{\delta}', \gamma_\delta\}+1$. Let $\gamma_\kappa = \sup_{\delta<\kappa} \gamma_\delta$.

Note that $S_{\gamma_\delta}<\mathfrak{b}_\kappa$ for all $\delta<\kappa$ and $\card{A}<\kappa$ for all $A \sub \alpha$.
Since $\card{\lambda^{<\kappa}}<\mathfrak{b}_\kappa$ for all $\lambda<\mathfrak{b}_\kappa$, it follows that 
$\card{S_{\gamma_\delta}^A}<\kappa$ for all $\delta<\kappa$ and all $A \subseteq \alpha$.
Then the family \[
\sset{h_{z, \gamma_\delta, A}}{\delta<\kappa, A \sub \alpha, z \in S_{\gamma_\delta}^A}\] 
is of size less than $\mathfrak{b}_\kappa$ and therefore there exists $h_\kappa \in \kappa^\kappa$ such that 
$h_{z, \gamma_\delta, A} \leskap h_\kappa$ for all $\delta<\kappa$, all $A \sub \alpha$
and all $z \in S_{\gamma_\delta}^A$. Similarly, the family
$\sset{I_{z, \gamma_\delta, A}}{\delta<\kappa, A \sub \alpha, z \in S_{\gamma_\delta}^A} \sub \rothkap$ 
is of size less than $\mathfrak{b}_\kappa$.
By Lemma~\ref{lem:kappa_boundedness_char} there exists $c \in \rothkap$ such that 
for all $\delta<\kappa$, all $A \sub \alpha$, all $z \in S_{\gamma_\delta}^A$, and all but fewer 
than $\kappa$ many $\eta<\kappa$ we have
\[
[c(\eta), c(\eta+1)) \cap I_{z, \delta, A} \neq \emptyset.
\]

Now we will prove that 
for each $t \in (S \cup \finkap)^\alpha$ and for all but less than $\kappa$ many $\eta<\kappa$, there is $\xi \in [c(\eta), c(\eta+1))$ such that $f(t)(\xi) \leq h(\xi)$.

Fix $t \in (S \cup \finkap)^\alpha$.
Let $A = \sset{\beta<\alpha}{t(\beta) = s_{\mu_\beta}\text{ for some } \mu_\beta<\gamma_\kappa}$. Let $\delta<\kappa$ be such that 
$\mu_\beta < \gamma_\delta$ for all 
$\beta \in A$. Note that
\[z = \seq{t(\beta)}{\beta \in A} \in S_{\gamma_\delta}^A\] and 
\[y = \seq{t(\beta)}{\beta \in \alpha \sm A} \in ((S \sm S_{\nu_{z, \delta, A}}) \cup \finkap)^{\alpha \sm A}.\]
Therefore,
for all but less than $\kappa$ many $\xi \in I_{z, \delta, A}$ and for all $\beta \in \alpha \sm A$ we have 
$y(\beta)(\xi) \geq h_{z, \delta, A}(\xi)$.
Then $f(t)(\xi) = f(z \cup y)(\xi) = f_{z, \gamma_\delta, A}(y)(\xi) \leq h_{z, \delta, A}(\xi) \leq h_\kappa(\xi)$ for all but fewer than $\kappa$ many $\xi \in I_{z, \delta, A}$. It follows that for all but fewer than $\kappa$ many $\eta<\kappa$,
we find $\xi \in I_{z,\delta, A} \cap [c(\eta), c(\eta+1))$, such that 
$f(t)(\xi) \leq h_\kappa(\xi)$.

Let $\eta_0$ be the smallest ordinal, such that for all $\eta>\eta_0$ there exists $\xi<\kappa$ with $f(t)(\xi) \leq h(\xi)$. 
Define $h' \in \kappa^\kappa$ in the following way: if $\xi \in [c(\eta), c(\eta+1))$ for some $\eta<\kappa$, then $h'(\xi) \coloneqq h_\kappa(c(\eta+2))$; otherwise take $\eta' \coloneqq \min\sset{\eta < \kappa}{\xi < c(\eta)}$ and let $h'(\xi) \coloneqq h'(c(\eta'))$.

Now fix $\eta \in (\eta_0, \kappa)$ and let $\xi \in [c(\eta), c(\eta+1))$. 
Take 
$\xi' \in [c(\eta+1), c(\eta+2))$ such that $f(t)(\xi') \leq h_\kappa(\xi')$.
Then \[f(t)(\xi) \leq f(t)(c(\eta+1)) \leq f(t)(\xi')\leq h_\kappa(\xi') \leq h_\kappa(c(\eta+2))=h'(\xi).\] 
Now let $\xi \notin \Un_{\eta \in (\eta_0, \kappa)} [c(\eta), c(\eta'+1))$ with $\xi \geq c(\eta_0)$. Let $\eta'$ be such that $h'(\xi) = h'(c(\eta'))$. Then $f(t)(\xi) \leq f(t)(c(\eta')) \leq h'(c(\eta')) = h'(\xi)$. 

Clearly there exists $h'' \in \rothkap$, such that 
$h' \leskap h''$.
Thus $f[(S \cup \finkap)^\alpha]$ is $\leskap$-bounded and by Proposition~\ref{prp:H_char}, the space $(S \cup \finkap)^\alpha$ is $\kappa$-Hurewicz.
\end{proof} 

The theorem above concludes our preparations to prove the main result of this work. We devote the remainder of this section to proving that $\mathfrak{b}_\kappa$-scale sets are productively $\kappa$-Hurewicz.

\subsection{$\mathfrak{b}_\kappa$-scale sets are productively $\kappa$-Hurewicz}

Let us first recall some basic definitions. We say that $G$ is a $G_\kappa$ set if it is an intersection of $\kappa$ many open sets. $F$ is a $F_\kappa$ set if it is a union of $\kappa$ many closed sets.
Recall that a regular cardinal $\kappa$ is \emph{weakly compact} if 
$2^\kappa$ is $\kappa$-compact. It can be shown that a weakly compact cardinal is strongly inaccessible. We say that an open cover $\cU$ of a space $X$ is a \emph{$\kappa$-cover} if $X \notin \cU$ and for any set $A \sub X$ with $\card{A}<\kappa$, there exists $U \in \cU$ such that $A \sub U$.
\blem[\protect{\cite[Fact 2.4]{amsalem2026combinatorialcoveringpropertiesuncountable}}]
\label{lem:fin_set_containment} 
Let $X$ be a space with $\card{X}\geq \kappa$ and $\cU$ be a $\kappa$-cover of $X$.
Then for each set $A \sub X$ with $\card{A}<\kappa$, there are $\kappa$ many sets $U \in \cU$ such that $A \sub U$.
\elem  

If we assume that $\kappa$ is a weakly compact cardinal, we get a characterization for $\kappa$-Hurewicz spaces that is analogous to the one for Hurewicz spaces in \cite[Theorem~5.7]{JMSS1996}.

\bthm\label{thm:kappa_Hur_char}
Let $\kappa$ be a weakly compact cardinal and $X \sub \PK$ be a space with $\card{X} \geq \kappa$. Then $X$ is $\kappa$-Hurewicz if and only if for each $G_\kappa$ set $G$ 
containing $X$ there exists an $F_\kappa$ set $F$ such that 
$X \sub F \sub G$.
\ethm 
\begin{proof} 
First suppose that $X$ is $\kappa$-Hurewicz and $X \sub G = \bigcap_{\alpha<\kappa} G_\alpha$ where $G_\alpha$ are open for each $\alpha<\kappa$. Without loss of generality, we may assume that $\seq{G_\alpha}{\alpha<\kappa}$ is a decreasing sequence. For each $x \in X$ and for each $\alpha < \kappa$ let $U_{x, \alpha}$ be a clopen neighborhood of $x$ such that \[U_{x, \alpha} \sub G_\alpha .\] 
Then $\sset{U_{x, \alpha}}{x \in X}$ is an open cover of $X$. 
Since $X$ is $\kappa$-Lindel\"{o}f, for each $\alpha<\kappa$ there is a subcover 
$\sset{U_{x_{\beta, \alpha}, \alpha}}{\beta<\kappa}$ of $\sset{U_{x, \alpha}}{x \in X}$.
Suppose that there exists $\alpha_0$ such that for all $\alpha \in (\alpha_0, \kappa)$ the cover $\sset{U_{x_{\beta, \alpha}, \alpha}}{\beta<\kappa}$ is not essentially of size $\kappa$.
Then for each $\alpha>\alpha_0$ there exists $\cV_\alpha \in [\sset{U_{x_{\beta, \alpha}, \alpha}}{\beta<\kappa}]^{<\kappa}$ such that $X \sub \Un \cV_\alpha$.
Define $F = \bigcap_{\alpha>\alpha_0} \Un \cV_\alpha$. Note that $F$ is closed, thus it is an $F_\kappa$ set and \[X \sub F \sub \bigcap_{\alpha>\alpha_0} G_\alpha = G.\]
Now assume that there is $\kappa$ many $\alpha<\kappa$ such that 
the cover $\sset{U_{x_\beta, \alpha}}{\beta<\kappa}$ is essentially of size $\kappa$.
Thus by passing to the subset of $\kappa$ of size $\kappa$ we may assume that all $\sset{U_{x_{\beta, \alpha}, \alpha}}{\beta<\kappa}$ are essentially of size $\kappa$.
Let 
\[
U_{\beta, \alpha} = \bigcup_{\xi \leq \beta} U_{x_{\xi, \alpha}, \alpha}
\]
and $\cU_\alpha = \sset{U_{\beta, \alpha}}{\beta<\kappa}$. Then by Lemma~\ref{lem:fin_set_containment} we have $\card{\cU_\alpha} = \kappa$ for all $\alpha<\kappa$, therefore $\cU_{\alpha} \in \Gamma_\kappa(X)$ for all $\alpha<\kappa$. Since 
$X$ is $\kappa$-Hurewicz, for each $\alpha<\kappa$, there are $\cV_{\alpha} \in [\cU_{\alpha}]^{<\kappa}$ such that 
\[\set{\Un \cV_{\alpha}}{\alpha < \kappa} \in \Gamma_\kappa(X).\] Since 
$\cU_\alpha$ is increasing for each $\alpha<\kappa$, then $\Un \cV_{\alpha} = \Un_{\xi < \beta_\alpha} U_{\xi, \alpha} \sub U_{\beta_\alpha, \alpha}$ for some 
$\beta_\alpha<\kappa$. Define 
$F_\alpha = \bigcap_{\xi \geq \alpha} U_{\beta_\xi, \xi}$ for all $\alpha<\kappa$ and $F = \Un_{\alpha<\kappa} F_\alpha$. Observe that 
$F_\alpha \sub \bigcap_{\xi \geq \alpha} G_{\xi} = G$, thus $F \sub G$. Now see that for each $x \in X$, $x \in U_{\beta_\alpha, \alpha}$ for all but fewer than $\kappa$ many $\alpha<\kappa$, thus $x \in F_\alpha$ for all but fewer than $\kappa$ many $\alpha<\kappa$. Thus
$X \sub F \sub G$ 

Now assume that for each $G_\kappa$ set $G$ with $X \sub G$, there exists an $F_\kappa$ set $F$ such that $X \sub F \sub G$. Let $\seq{\cU_\alpha}{\alpha<\kappa}$ be a sequence of open covers of $X$ essentially of size $\kappa$. Observe that $G = \bigcap_{\alpha<\kappa}(\Un \cU_\alpha)$ is a $G_\kappa$ set containing $X$, thus there exists an 
$F_\kappa$ set $F$ such that $X \sub F \sub G$. Let $F = \Un_{\alpha<\kappa} F_\alpha$, where $F_\alpha$ are closed. We may assume that $\seq{F_\alpha}{\alpha<\kappa}$ is an increasing sequence. Since $F_\alpha$ is $\kappa$-compact 
and $F_\alpha \sub \Un \cU_\alpha$ for all $\alpha<\kappa$, there exists $\cV_\alpha \in [\cU_\alpha]^{<\kappa}$ such that 
$F_\alpha \sub \Un \cV_\alpha$. Note that $\Un \cV_\alpha \neq X$ for all $\alpha<\kappa$ and for each $x \in X$ we have that $x \in F_\alpha \sub \Un \cV_\alpha$ for all but less than $\kappa$ many $\alpha<\kappa$. Thus $\sset{\Un \cV_\alpha}{\alpha<\kappa} \in \Omega_\kappa(X)$. By Lemma~\ref{lem:fin_set_containment}, $\card{\sset{\Un \cV_\alpha}{\alpha<\kappa}} = \kappa$, thus $\sset{\Un \cV_\alpha}{\alpha<\kappa} \in \Gamma_\kappa(X)$.
\end{proof}

\blem\label{lem:Gen_Pol_Zakrzewski_obs}
Let $\kappa$ be weakly compact, $X$ be a $\mathfrak{b}_\kappa$-scale and $\finkap \sub G \sub \PK$ for some 
$G_\kappa$ set $G$. 
Then there exists an $F_\kappa$ set $F$ such that 
$\finkap \sub F$ and $\card{X \sm F} < \mathfrak{b}_\kappa$.
\elem 
\begin{proof} 
Let $G$ be a $G_\kappa$ set containing $\finkap$. By Lemma~\ref{lem:different_face_of_kappa_Cantor} the spaces $\PK$ and $\mathcal{Z}_\kappa$ are homeomorphic, thus we can work with the space $\mathcal{Z}_\kappa$. See that the set 
$\mathcal{Z}_\kappa \sm G \sub \rothGEN$ and 
$\mathcal{Z}_\kappa \sm G$ is an $F_\kappa$ set. Since $\mathcal{Z}_\kappa$ is $\kappa$-compact, it follows that $\mathcal{Z}_\kappa \sm G$ is a $K_\kappa$ space. 
Thus there exists 
$b \in \rothGEN$ such that $x \leskap b$ for all 
$x \in \mathcal{Z}_\kappa \sm G$. 
Since $X$ is a $\fbkap$-scale, there exists $\alpha<\mathfrak{b}_\kappa$ such that 
\[
\card{\sset{\xi < \kappa}{b(\xi) < x_\alpha(\xi)}}=\kappa.
\]
Let $F = \sset{x \in \mathcal{Z}_\kappa}{x_\alpha \leskap x}$. By the definition of $F$ we see that 
$\finkap \sub F \sub G$ and $\card{X \sm F}<\mathfrak{b}_\kappa$.

Now we show that $F$ is an $F_\kappa$ set. Let $F_\xi = \sset{x \in \mathcal{Z}_\kappa}{[x_\alpha \leq x] \supseteq [\xi, \kappa)}$. Observe that $F = \Un_{\xi<\kappa} F_\xi$. It remains to show that $F_\xi$ is closed for each $\xi<\kappa$. Let $\xi<\kappa$ and take $x \in \mathcal{Z}_\kappa \sm F_\xi$. Then there is $\gamma \geq \xi$ such that $x(\gamma)<x_\alpha(\gamma)$. Since
$x_\alpha(\gamma) \in \kappa$, it follows that $x(\gamma) \in \kappa$. Thus $x(\delta) \in \kappa$ for all $\delta<\gamma+1$. Let 
\[V \coloneqq \sset{y \in \mathcal{Z}_\kappa}{y(\xi) = x(\xi) \text{ for all } \xi<\gamma+1}.\]
Observe that $V$ is an open neighborhood of $x$ and $V \sub \mathcal{Z}_\kappa \sm F_\xi$.
Indeed take $y \in V$. Then $y(\xi) = x(\xi)$ for all $\xi<\gamma+1$ and $x_\alpha(\gamma)>x(\gamma)=y(\gamma)$, hence $y \notin F_\xi$.
Therefore $F_\xi$ is closed for each $\xi<\kappa$ and $F$ is an $F_\kappa$ set.
\end{proof} 
\bthm 
Let $\kappa$ be a weakly compact cardinal and $X$ be a $\mathfrak{b}_\kappa$-scale.
Then $X \cup \finkap$ is productively $\kappa$-Hurewicz.
\ethm 
\begin{proof} 
Let $Y$ be $\kappa$-Hurewicz and let $G$ be a $G_\kappa$ set such that
\[
(X \cup \finkap) \x Y \sub G \sub \PK \x \PK.
\]
By Theorem~\ref{thm:kappa_Hur_char}
it suffices to show that there is an $F_\kappa$ set $F$ such that 
\[
(X \cup \finkap) \x Y \sub F \sub G.
\]
By $\pi_X$ and $\pi_Y$ we denote the projection onto the first and second coordinates, respectively. For $x \in X \cup \finkap$, define 
$G_x = \pi_Y[G \cap (\{x\} \x \PK)]$ and let $G' = \bigcap_{x \in \finkap} G_x$.

Observe that $G_x$ is a $G_\kappa$ set for each $x \in \finkap$, thus $G'$ is a $G_\kappa$ set as well.
Furthermore $Y \sub G'$. Indeed take any $y \in Y$. Then for any $x \in \finkap$ we have that 
$(x, y) \in G$, thus 
$(x, y) \in G \cap (\{x\} \x \PK)$. It follows that $y \in G_x$.

Since $Y$ is $\kappa$-Hurewicz, there exists an $F_\kappa$ set $F'$ such that $Y \sub F' \sub G'$.
Now observe that $(\PK \x F') \sm G$ is an $F_\kappa$ set. Since $\PK \x \PK$ is $\kappa$-compact, by Lemma~\ref{lem:closed_subset_of_compact_is_compact}, it follows that 
$(\PK \x F') \sm G$ is a $K_\kappa$ set. Thus $T \coloneqq \pi_X[(\PK \x F') \sm G]$ is a $K_\kappa$ set. Furthermore $T \sub \rothGEN$. Indeed suppose that there exists $x \in \finkap$ such that
$x \in T$. Then there exists $y \in Y$ such that 
$(x, y) \in (\PK \x F') \sm G$. Then $(x, y) \in \finkap \x F'$, it particular $y \in G'$, thus 
$y \in G_x$. It follows that 
$(x, y) \in G$, a contradiction.

Therefore $\finkap \sub \PK \sm T \sub \PK$ and
by Lemma~\ref{lem:Gen_Pol_Zakrzewski_obs} applied to $\PK \sm T$ there exists an $F_\kappa$ set $H \sub \PK$ such that 
$\finkap \sub H \sub \PK \sm T$ and $\card{X \sm H}<\mathfrak{b}_\kappa$.
Now see that $H \x Y \sub H \x F' \sub G$. Note that $H \x F'$ is an
$F_\kappa$ set. Since $\card{X \sm H}<\mathfrak{b}_\kappa$, then $(X \sm H) \x Y$ is a $\kappa$-Hurewicz set contained in $G$, thus there exists an $F_\kappa$ set $F''$ such that $(X \sm H) \x Y \sub F'' \sub G$. Let $F \coloneqq (H \x F') \cup F''$.
Then $F$ is an $F_\kappa$ set and
\[
(X \cup \finkap) \x Y \sub F \sub G.\qedhere
\]
\end{proof}

\section{Forcing a $K_\kappa$ scale set}

We turn now to the main consistency result of this article. 
It turns out that under the assumption of $\kappa$ being an indestructibly weakly compact cardinal, for any given $\mathfrak{b}_\kappa$-scale we can use a version of Solovay's almost disjoint forcing at $\kappa$ with this fixed $\mathfrak{b}_\kappa$-scale set as a parameter to turn this set into a $\mathfrak{b}_\kappa$-scale set that is $K_\kappa$ in the forcing extension. The crucial step is to prove that the forcing preserves the $\leskap$-unboundedness of all $\leskap$-unbounded ground model sets $X \subseteq \kappa^\kappa$. An essential ingredient of the argument is the fact that any $\alpha$-th power of a $\mathfrak{b}_\kappa$-scale set is $\kappa$-Hurewicz for every $\alpha<\kappa$ as we proved in Theorem \ref{b_k-scale set and k-Hurewicz}. 

Let us start by briefly fixing some preliminaries.
Suppose $T \subseteq 2^{<\kappa}$ is a set.\footnote{The reader should resist the urge to assume that $T$ is necessarily a tree, i.e.\ closed under initial segments.} Let the height $\height(T)$ of $T$ be defined as $\sup \sset{\dom(t)+1}{t \in T}$ and let $[T]$ denote the set of branches through $T$:
\[
    [T] = \sset{x \in 2^\kappa}{\forall i < \kappa\ (x \restriction i \in T)};
\]
this is a closed subset of $2^\kappa$.
For sets $S,T \subseteq 2^{<\kappa}$ we write $S \lhd T$ if $T$ is an end-extension of $S$, i.e. $S = T \cap 2^{<\height(S)}$.

We also recall some basic forcing properties. Let $\lambda$ be a cardinal. A forcing poset $\mathbb P$ has the $\lambda$-c.c. if every antichain has size ${<}\lambda$; $\mathbb P$ is ${<}\lambda$-closed if for every ordinal $\delta < \lambda$ and every decreasing sequence $\la p_\xi : \xi < \delta \ra$ of conditions in $\mathbb P$ there is a condition $p \in \mathbb P$ such that $p \leq p_\xi$ for all $\xi < \delta$. Note that $\mathbb{P}$ being ${<}\lambda$-closed implies that $[\lambda]^{<\lambda}$ and $2^{<\lambda}$ in the generic extension coincide with $[\lambda]^{<\lambda}$ and $2^{<\lambda}$ in the ground model. Recall that ${<}\lambda$-closed forcings preserve all cardinals up to $\lambda$ and $\lambda$-c.c. forcings preserve all cardinals above $\lambda$.

Our main result requires the use of a weakly compact cardinal; moreover, it is necessary that this weakly compact cardinal remain weakly compact in a particular forcing extension. Let us call weakly compact cardinals that are weakly compact in all ${<}\kappa$-closed, $\kappa^+$-c.c.\ forcing extensions \emph{indestructibly weakly compact}.
To our knowledge, the consistency strength of an indestructibly weakly compact cardinal is greater than that of a weakly compact, though such cardinals can still exist in forcing extensions of $L$. This follows from a result of Johnstone \cite{johnstoneStronglyUnfoldableCardinals2008} for the preservation of a large cardinal property of Villaveces \cite{villavecesChainsEndElementary1998}.

\bdfn[\protect{\cite{villavecesChainsEndElementary1998}}]
	Let $\theta$ be an ordinal. We say an inaccessible cardinal $\kappa$ is $\theta$-\emph{strongly unfoldable} if for all transitive models $M$ of ZF$^-$ (ZF without the Power Set Axiom) such that $\card{M} = \kappa, \kappa \in M$ and $M^{<\kappa} \subseteq M$, there exists a transitive model $N$ with $V_{\theta} \cup \{\theta\} \subseteq N$ and an elementary embedding $j : M \hookrightarrow N$ with critical point $\kappa$ and $j(\kappa) \geq \theta$.
	
	Furthermore, call $\kappa$ strongly unfoldable if it is $\theta$-strongly unfoldable for all $\theta$. 
\edfn

Strongly unfoldable cardinals are weakly compact and are also strongly unfoldable in the constructible universe $L$ \cite{villavecesChainsEndElementary1998}, hence from the perspective of consistency strength they are only a gentle strengthening of a weakly compact.

\bthm [Johnstone preparation \protect{\cite{johnstoneStronglyUnfoldableCardinals2008}}] \label{th: johnstone}
	For any $\kappa$ strongly unfoldable there is a forcing extension in which the strong unfoldability of $\kappa$ is indestructible under ${<}\kappa$-closed, $\kappa$-proper\footnote{We do not formally define $\kappa$-properness, instead merely remark on the fact that analogously to regular properness, $\kappa$-properness is implied by the $\kappa^+$-c.c. and preserved by two-step forcing iterations.} forcing notions. In particular, the forcing turns $\kappa$ into an indestructibly weakly compact cardinal.
\ethm

For the rest of the section, it is assumed that $\kappa$ is indestructibly weakly compact. Furthermore, let us assume $2^\kappa = \kappa^+$; this is possible, as $2^\kappa$ may be subsequently collapsed down to $\kappa^+$ using a ${<}\kappa^+$-closed forcing after the Johnstone preparation.

We will use a version of Solovay's almost disjoint forcing at $\kappa$ \cite{jensen1970,luckeSigma1_1definabilityUncountable2012}.
\bdfn 
    For a set $Y \subseteq 2^\kappa$ let $\bbP(Y)$ be the partial order consisting of conditions $p = \langle t_p, A_p \rangle$, where
    \begin{itemize}
        \item $t_p \subseteq 2^{< \kappa}$ is a set of height $\height(t_p) < \kappa$;
        \item $A_p \subseteq Y$ and $|A_p| < \kappa$;
    \end{itemize}

    The ordering is given by $q \leq p$ if and only if 
    \begin{itemize}
        \item $\height(t_q) \geq \height(t_p)$,
        \item $t_p \lhd t_q$,
        \item $A_q \supseteq A_p$ and
        \item for each $\iota$ with $\height(t_p) \leq \iota < \height(t_q)$ and $a \in A_p$ we have $a \restriction \iota \in t_q$.
    \end{itemize}
\edfn

\blem \label{cardinal_preservation}
    $\bbP(Y)$ is ${<}\kappa$-closed and has the $\kappa^+$-c.c.. In particular, $\bbP(Y)$ preserves cardinals. 
\elem

\begin{proof}
    If $\la p_i : i < \delta \ra$ is a decreasing sequence in $\bbP(Y)$ of length ${<}\kappa$, then
    \[
        \left \la \bigcup_{i < \delta} t_{p_i}, \bigcup_{i < \delta} A_{p_i} \right \ra
    \]
    is a lower bound of the sequence. 

    Clearly, any two conditions with the same first coordinate are compatible, of which there are only $\kappa$-many.
\end{proof}

Given a $\bbP(Y)$-generic filter $G$ we can define $T_G = \bigcup_{p \in G} t_p$. This is a subset of $2^{<\kappa}$ of height $\kappa$.

In contrast to the situation on $\omega$, L\"ucke and Holy\footnote{The first author would like to thank Peter Holy for several conversations on the matter.} proved that the coding provided by almost disjoint forcing displays a remarkable degree of absoluteness in the generalized setting \cite[Lemma~4.1]{holy2017}. We give a simplified version of their argument sufficient for our purposes.
\bthm[L\"ucke and Holy] \label{th: coding}
    Suppose $G$ is $\bbP(Y)$-generic. Then $V[G] \models \bigcup_{\iota < \kappa} \left[T_G \cup 2^{<\iota}\right] = Y$.
\ethm
\begin{proof}
    First we prove $V[G] \models \bigcup_{\iota <\kappa} \left[T_G \cup 2^{<\iota}\right] \supseteq Y$. This follows by a density argument. Suppose $p \in \bbP(Y)$ and $y \in Y$. We claim that $\langle t_p, A_p \cup \{y\}\rangle \forces y \in [T_{\name{G}} \cup 2^{<\height(t_p)}]$. Indeed, let $H \ni \langle t_p, A_p \cup \{y\}\rangle$ be a generic filter and let $\iota \in \kappa \setminus \height(t_p)$. Notice that we can enlarge the height of the first component of the forcing densely by the following argument. For every given $r = \la t_r, A_r \ra$ and $\xi < \kappa$ holds that $\la t_r \cup \sset{a \restriction \zeta}{a \in A_r, \height(t_r) \leq \zeta < \xi}, A_r \ra \leq r$. Therefore, we can find $p' \in H$ with $\height(t_{p'}) > \iota$ and $p' \leq \la t_p, A_p \cup \{y\} \ra$. Thus, by the last item of the definition  of the ordering of $\bbP(Y)$, $y \restriction \iota \in t_{p'} \subseteq T_H$.  

   On the other hand, let $\name{\tau}$ be a $\bbP(Y)$-name for a real not in $Y$, and towards a contradiction suppose
    \[
    p \forces \name{\tau} \in \bigcup_{\iota < \kappa} \left[T_{\name{G}} \cup 2^{<\iota}\right].
    \]
   Without loss of generality assume $p \forces \name{\tau} \in \left[T_{\name{G}} \cup 2^{<\iota}\right]$ for some $\iota < \kappa$. 
    We now construct a decreasing sequence $\langle p_n : n < \omega \rangle$ of conditions and a sequence $\langle w_n : n < \omega \rangle$ of elements of $2^{<\kappa}$ such that
    \begin{itemize}
        \item $p_0$ = $p$, $w_0 = \emptyset$, $\dom(w_1) > \iota$;
        \item $w_n \subsetneq w_{n+1}$;
        \item $p_{n} \forces w_{n} \subseteq \name{\tau}$;
        \item for each $a \in A_{p_n}$ we have $w_{n+1} \not \subseteq a$.
    \end{itemize}
    To see how $p_{n+1}$ is constructed from $p_n$, note that since $\forces \dot{\tau} \notin \check{Y}$, for each $a \in A_{p_n}$ we have $p_n \forces \exists \beta (\name{\tau}(\beta) \neq a(\beta))$. By using ${<}\kappa$-closure and deciding the values of this $\beta$ and of $\name{\tau} \restriction (\beta + 1)$, we can find an $w_{n+1} \supsetneq w_n$ and a condition $p_{n+1} \leq p_n$ with 
    \[
    p_{n+1} \forces w_{n+1} \subseteq \name{\tau}  \text{ and } w_{n+1} \not \subseteq a \text{ for all } a \in A_{p_n}. 
    \]

    Set now $q = \langle \bigcup_{n < \omega} t_{p_n}, \bigcup_{n < \omega} A_{p_n} \rangle$ and $\bar{w} = \bigcup_{n < \omega} w_n$. Then $q \forces \bar{w} \subseteq \name{\tau}$, but also $q \forces \bar{w} \not \subseteq a$ for all $a \in A_q$. The latter immediately implies that $q' = \langle t_q \cup (2^{\dom(\bar{w})} \setminus \{\bar{w}\}), A_q \rangle$, is a condition, and furthermore $q' \forces \bar{w} \notin T_{\name{G}}$. But we also have $\dom(\bar{w}) > \iota $ and $q' \forces \bar{w} \subseteq \name{\tau}$, so $q' \forces \name{\tau} \notin \left[T_{\name{G}} \cup 2^{<\iota} \right]$, contradiction.
\end{proof}

\brem
    Note that the coding provided by Theorem~\ref{th: coding} is impossible in the countable setting; a result of Groszek and Slaman \cite{groszek1998} shows that any uncountable Borel set in a c.c.c.\ forcing extension must contain reals not in the ground model. 
\erem

We will now show that using a scale set as above as a parameter for the forcing $\bbP(Y)$ preserves $\leskap$-unbounded ground model sets.
The proof uses ideas from the work of Chodounsk\'{y}, Repov\v{s} and Zdomskyy~\cite[Lemma~5.3]{ChReZd}.

\bthm \label{th: preserve unbounded}
    Suppose $Y^\alpha$ is $\kappa$-Hurewicz for all $\alpha < \kappa$ and let $X \subseteq \kappa^\kappa$ be an $\leskap$-unbounded family. Then $\bbP(Y) \forces$ $\check{X}$ is $\leskap$-unbounded.
\ethm

\begin{proof}
On the contrary, suppose that 
some $p_0 \in \bbP(Y)$ forces $X$ to be $\leskap$-bounded.
Therefore there exist a $\bbP(Y)$-name $\name{g}$ for an element of
$\kappa^\kappa$, and
for every $x\in X$ a condition $p_x \leq p_0$
and $\xi_x\in \kappa$ such that $p_x$ forces
$x(\xi)<\name{g}(\xi) $ for all $\xi\geq\xi_x$.
Since $X$ cannot be covered by $\kappa$ many of its $\leskap$-bounded subsets and there are only $\kappa$ many choices for $\xi_x$ and $t_{p_x}$, there is no loss of generality in assuming that
there are $\xi_*$ and $t_*$ such that
$\xi_x = \xi_*$ and $t_{p_x} = t_*$ for all $x\in X$.

Call a $t$ \emph{putative} if it is a subset of $2^{<\kappa}$ of height ${<}\kappa$ that satisfies $t_* \lhd t$.
Given $\xi\in\kappa$, let us denote by 
$\mathcal T_\xi$ the family of all putative $t$ for which there exists a
$D_t\subseteq Y$ such that $\la t,D_t\ra$ is a condition in $\bbP(Y)$ deciding $\name{g}(\xi)$ to be equal to some ordinal. Since any two conditions with the same first coordinate are compatible, this ordinal must be uniquely determined by $t$; denote it by $g_t(\xi)$. Set
$\bar{Y}=\sqcup_{\alpha\in\kappa}Y^\alpha$ equipped with the direct sum topology and note that since the union of $\kappa$-many $\leskap$-bounded subsets of $\rothkap$ is $\leskap$-bounded, $\bar{Y}$ is $\kappa$-Hurewicz by Proposition~\ref{prp:H_char}. 

Now, for each putative $t$ we consider the following clopen subset of $\bar{Y}$:

\begin{align*}
\mathcal{O}_t \coloneqq&  \sset{B \in \bar{Y}}{\langle t , \rng(B) \rangle \leq \langle t_*, \rng(B) \rangle} = \sset{B \in \bar{Y}}{\forall b \in \rng(B)\ \forall \iota \in [\height(t_*), \height(t))\ (b \restriction \iota \in t)}\\
=&\set{B \in \bar{Y}}{\forall b \in \rng(B)\  b \in\bigcap_{\iota \in [\height(t_*), \height(t))}\ \left(\Un_{b' \in t \cap 2^\iota}\ [b']\right)}.
\end{align*}

Suppose that $B \in \bar{Y}$. Then for every $\xi\in\kappa$ there exists a condition $q \leq \la t_*, \rng(B) \ra$ which decides $\name{g}(\xi)$; in particular, we have $t_* \lhd t_q$ and $\rng(B) \subseteq A_q$, which yields $t_q \in\mathcal T_\xi$. From this we can conclude that
\[
\sset{\mathcal{O}_t}{t\in\mathcal T_\xi}
\]
is an open cover of $\bar{Y}$ for all $\xi\in\kappa$. By the $\kappa$-Hurewicz property of $\bar{Y}$ there exists a 
sequence $\la \mathcal T'_\xi:\xi\in\kappa\ra$ such that
 $\mathcal T'_\xi\in[\mathcal T_\xi]^{<\kappa}$ for all $\xi$,
 and for every 
 $B\in \bar{Y}$ the set
$$ \big\{\xi\in\kappa:B\in\bigcup\sset{\mathcal{O}_t}{t\in\mathcal T'_\xi}\big\}$$
is co-bounded in $\kappa$. For every $\xi$ let us set
$h(\xi)=\sup\sset{g_t(\xi)}{t\in\mathcal T'_\xi}+1$. 

It remains to prove that $h$ is an upper bound for $X$ in the ground model, which
would contradict our assumption that $X$ is $\leskap$-unbounded and thus
finish the proof. To this end, let us fix $x\in X$
and find $\eta\geq\xi_*$ such that 
$B\in\bigcup\sset{\mathcal{O}_t}{t\in\mathcal T'_\xi}$ for all $\xi\geq\eta$,
where $B\in \bar{Y}$ is some element of $Y^{|A_{p_x}|}$
with $\rng(B)=A_{p_x}$. Fix $\xi\geq\eta$ and find
$t\in\mathcal T'_\xi$ such that $B\in \mathcal{O}_t$. Thus, 
$\la t,A_{p_x}\cup D_t\ra$ is a condition in $\bbP(Y)$ which is stronger than both
$\la t,D_t\ra$ and $\la t_*,A_{p_x}\ra$. In particular it forces 
$$ x(\xi)<\name{g}(\xi)=g_t(\xi)< \sup\sset{g_t(\xi)}{t\in\mathcal T'_\xi}+1=h(\xi),$$
which completes our proof of $x\leskap h$ because $\xi\geq\eta$ was chosen arbitrarily.
\end{proof}

\bcor
    Assuming $\kappa$ is indestructibly weakly compact, there is a model with a $\mathfrak{b}_\kappa$-scale set that is $K_\kappa$.
\ecor

\begin{proof} 
    Start with a model of $2^\kappa = \kappa^+$ and let $S \in V$ be a $\mathfrak{b}_\kappa$-scale. By Lemma~\ref{lem:different_face_of_kappa_Cantor}, $\mathcal{Z}_\kappa$ is homeomorphic to $2^\kappa$. Let $Y \subseteq 2^\kappa$ be a homeomorphic copy of the scale set $S \cup \finkap$. Since $\kappa^{<\kappa} = \kappa < \mathfrak{b}_\kappa$, $Y^\alpha$ is $\kappa$-Hurewicz for all $\alpha < \kappa$ by Theorem~\ref{b_k-scale set and k-Hurewicz}. By Theorem~\ref{th: preserve unbounded}, $S$ remains $\leskap$-unbounded after forcing with $\bbP(Y)$, and by Lemma~\ref{cardinal_preservation}, all cardinals are preserved. Together with the inequality $\mathfrak{b}_\kappa > \kappa$, these facts imply that $\mathfrak{b}_\kappa = \kappa^+$ in the extension and that $S$ remains a $\mathfrak{b}_\kappa$-scale. Moreover, Lemma~\ref{cardinal_preservation} implies that $\finkap$ is unchanged in the extension. Thus, $S \cup \finkap$ remains a $\mathfrak{b}_\kappa$-scale set in the extension. 
    By Theorem~\ref{th: coding}, we also know that $Y$ is a $\kappa$-union of closed subsets of $2^\kappa$ in the extension; since $\kappa$ remains weakly compact, the $\kappa$-Cantor space in the extension is $\kappa$-compact, as are all of its closed subspaces. Hence $S \cup \finkap$ is a $\mathfrak{b}_\kappa$-scale set that is simultaneously $K_\kappa$.
\end{proof}
A suitable iteration of this forcing might yield a model in which every $\mathfrak{b}_\kappa$-scale set is $K_\kappa$. This would differ considerably from what happens in the countable case. We leave the following question open.
\bprb
    Assuming $\kappa$ is indestructibly weakly compact, is there a model where all $\mathfrak{b}_\kappa$-scale sets are $K_\kappa$?
\eprb

\bibliography{bibliography}
\bibliographystyle{abbrv}

\end{document}